\documentclass[11pt,a4paper]{article}
\usepackage[T1]{fontenc}
\usepackage[utf8]{inputenc}
\usepackage{lmodern,microtype}
\usepackage[margin=28mm]{geometry}
\usepackage{amsmath,amssymb,amsthm,mathtools,bm,mathrsfs}
\usepackage{booktabs,array,enumitem,aliascnt}
\usepackage{graphicx}
\usepackage{placeins}
\usepackage[numbers,sort&compress]{natbib}
\usepackage{xurl}
\usepackage[hidelinks]{hyperref}
\usepackage[capitalise,noabbrev,nameinlink]{cleveref}

\usepackage{xcolor}

\hypersetup{
 pdftitle={Concentration inequalities and Lasso estimation for high-dimensional fractional Ornstein-Uhlenbeck processes},
 pdfauthor={Dmytro Marushkevych and Jesse Wallbrink},
 pdfsubject={Likelihood concentration and sparse drift estimation for every Hurst index},
 pdfkeywords={fractional Brownian motion, Ornstein-Uhlenbeck process, Lasso, concentration inequality, Cameron-Martin space}
}
\numberwithin{equation}{section}
\newtheorem{theorem}{Theorem}[section]
\newaliascnt{proposition}{theorem}
\newtheorem{proposition}[proposition]{Proposition}
\aliascntresetthe{proposition}
\newaliascnt{lemma}{theorem}
\newtheorem{lemma}[lemma]{Lemma}
\aliascntresetthe{lemma}
\newaliascnt{corollary}{theorem}
\newtheorem{corollary}[corollary]{Corollary}
\aliascntresetthe{corollary}
\theoremstyle{definition}
\newaliascnt{assumption}{theorem}
\newtheorem{assumption}[assumption]{Assumption}
\aliascntresetthe{assumption}
\newaliascnt{definition}{theorem}
\newtheorem{definition}[definition]{Definition}
\aliascntresetthe{definition}
\theoremstyle{remark}
\newaliascnt{remark}{theorem}
\newtheorem{remark}[remark]{Remark}
\aliascntresetthe{remark}
\newcommand{\R}{\mathbb R}
\newcommand{\E}{\mathbb E}
\newcommand{\PP}{\mathbb P}

\newcommand{\dd}{\,\mathrm d}
\newcommand{\op}{\mathrm{op}}
\newcommand{\HS}{\mathrm{HS}}
\newcommand{\supp}{\operatorname{supp}}
\newcommand{\tr}{\operatorname{tr}}

\newcommand{\rank}{\operatorname{rank}}

\newcommand{\norm}[1]{\left\lVert #1\right\rVert}
\newcommand{\abs}[1]{\left\lvert #1\right\rvert}

\DeclareMathOperator*{\argmin}{arg\,min}
\allowdisplaybreaks[2]
\setlist[enumerate]{itemsep=3pt,topsep=5pt}
\setlist[itemize]{itemsep=3pt,topsep=5pt}
\title{Concentration inequalities and Lasso estimation for high-dimensional
fractional Ornstein-Uhlenbeck processes}
\author{Dmytro Marushkevych\thanks{School of Mathematics and Statistics,
UNSW Sydney, Sydney NSW 2052, Australia.
Email: \href{mailto:d.marushkevych@unsw.edu.au}{\nolinkurl{d.marushkevych@unsw.edu.au}}.}
\and Jesse Wallbrink\thanks{School of Mathematics and Statistics,
UNSW Sydney, Sydney NSW 2052, Australia.
Email: \href{mailto:j.wallbrink@student.unsw.edu.au}{\nolinkurl{j.wallbrink@student.unsw.edu.au}}.}}
\date{}
\begin{document}
\maketitle

\begin{abstract}

We study the estimation of a sparse drift matrix from a continuously
observed multidimensional fractional Ornstein-Uhlenbeck process
with known Hurst index $H\in(0,1)$. Under an exponential stability
condition on the drift matrix, we establish concentration
inequalities for quadratic forms of the empirical information
matrix with an exponent proportional to the observation horizon
$T$, for every fixed Hurst index. The proof relies on an operator
representation that allows us to compare the fractional model
with its Brownian counterpart through bounded invertible operators.
This comparison also yields explicit upper and lower bounds on
the normalized Fisher information. 

Using these results, we derive a restricted eigenvalue property
and control the martingale noise, leading to a non-asymptotic
oracle inequality for the Lasso estimator based on the
fundamental-martingale likelihood. For an exactly sparse drift
matrix, under appropriate conditions on the penalty parameter
and the observation horizon, we obtain a squared Frobenius error
bound of order $s_0\log(d^2/\delta)/T$ with probability at least
$1-\delta$, where $s_0$ denotes the number of nonzero drift
entries. All constants are explicit in the Hurst index and
the drift stability parameters.

\end{abstract}


\section{Introduction}\label{sec:introduction}

The drift matrix of a multivariate Ornstein-Uhlenbeck process describes both
mean reversion and interactions between its coordinates. Estimating this
matrix becomes a high-dimensional problem when the number of coordinates
is large relative to the observation horizon. An entrywise sparsity
assumption makes penalised likelihood a natural approach, but the accuracy
of the resulting estimator depends on concentration of a random
information matrix. This paper establishes such concentration for
fractional Ornstein-Uhlenbeck processes throughout the Hurst range
$H\in(0,1)$.

We observe continuously on $[0,T]$ the solution of 

\begin{equation}\label{eq:intro-model}
 \dd X_t=-A_0X_t\dd t+\dd W_t^H,\qquad X_0=0,
\end{equation}

\noindent where $A_0$ is an unknown real $d\times d$ matrix and $W^H$ has independent
standard fractional Brownian components. The Hurst index $H$ is known. Since the noise is additive,
\eqref{eq:intro-model} is defined by an ordinary integral equation driven
by a continuous path for every $H\in(0,1)$. We assume that $A_0$ is
exponentially stable, allowing nonsymmetric matrices, complex eigenvalues,
and nontrivial Jordan blocks.

\subsection{Related work}

Sparse inference for continuously observed Brownian Ornstein-Uhlenbeck
processes was developed by \citet{Gaiffas2019}, who studied Lasso and
adaptive-Lasso procedures, and by \citet{Ciolek2020}, who established
nonasymptotic bounds for Lasso and Dantzig estimators.
\citet{Ciolek2025} extended Lasso oracle inequalities to multivariate
parametric diffusion models using concentration and empirical-process
arguments. \citet{Marushkevych2026} investigated adaptive Lasso for
high-dimensional diffusions and established conditions for support
recovery and asymptotic normality. Discrete observation introduces
additional errors, analysed by \citet{Amorino2025}. A complementary form
of structural regularisation is studied by \citet{MarushkevychNuclear2026}:
their weighted nuclear elastic-net estimator combines a nuclear-norm
penalty with ridge regularisation for exactly or approximately low-rank
Brownian Ornstein-Uhlenbeck drifts. Exact rank deficiency allows
non-stable directions, whereas the present paper concerns entrywise
sparsity under exponential stability.

For fractional noise, the fundamental-martingale representation of
\citet{Norros1999} provides a Gaussian innovation process with a
deterministic quadratic variation. It underlies the likelihood and
filtering constructions in \citet{Kleptsyna2000,Kleptsyna2002}.
\citet{Bercu2011} obtained sharp large-deviation results for the scalar
fractional Ornstein-Uhlenbeck likelihood in the regime $H>1/2$, and
\citet{Marushkevych2016} studied large deviations for the maximum
likelihood drift estimator in the mixed fractional model. 


Concentration for dependent observations is a separate ingredient in
high-dimensional estimation. Relevant developments include regularised
estimation for stable Gaussian time series in \citet{Basu2015},
concentration for scalar ergodic diffusions in \citet{Aeckerle2021}, and
concentration for functionals of stochastic differential equations with
additive fractional noise in \citet{Varvenne2019}. The deterministic
oracle arguments used below build on the high-dimensional regression
theory of \citet{Bickel2009,Raskutti2010,Buhlmann2011}. The analytic issue
specific to our model is the control of the likelihood and information matrix after
the fractional observation transform.

\subsection{Fundamental martingale, information matrix and the operator approach}

The fundamental-martingale transform converts \eqref{eq:intro-model} into
\[
 \dd Z_t=-A_0Q_t\dd w_t^H+\dd M_t,
\]
where $M$ is a continuous Gaussian martingale with deterministic
$w^H$, and $Q$ is a linear transform of the observed path. These objects
are defined precisely in \cref{sec:model}. The information matrix is
\begin{equation}\label{eq:intro-information}
 C_T=\frac1T\int_0^T Q_tQ_t^\top\dd w_t^H
\end{equation}
and its concentration cannot be read directly from the
covariance decay of $X$.

Our argument uses the Cameron-Martin geometry of the noise to compare convolution operator in fundamental-martingale coordinates with the Brownian Ornstein-Uhlenbeck
resolvent
\[
 (\mathcal R_{A_0,T}f)(t)
 =\int_0^t e^{-A_0(t-s)}f(s)\dd s.
\]
The fractional-calculus representation of the canonical synthesis
operator in \citet[Theorem~2.1]{DecreusefondUstunel1999}, together with
the Cameron-Martin viewpoint in \citet{Picard2011}, leads to
\[
 K_{H,T}=\mathfrak c_H I_{0+}^{H+1/2}V_{\alpha,T},
 \qquad \alpha=|H-1/2|.
\]
Here $I_{0+}^{H+1/2}$ is a left fractional integral,
$\mathfrak c_H$ is a scalar normalisation, and $V_{\alpha,T}$ is a
bounded invertible operator on $L^2(0,T)$. We prove the explicit estimates
\begin{equation}\label{eq:intro-factor-bounds}
 \norm{V_{\alpha,T}}_{\op}\le\frac1{\sin(\pi H)}\qquad \text{and} \qquad
 \norm{V_{\alpha,T}^{-1}}_{\op}\le1
\end{equation}
uniformly over $T>0$. Fractional integration commutes with the stable convolution. After
identifying the canonical and fundamental-martingale coordinates, the
operator associated with $Q$ is therefore unitarily equivalent to
\begin{equation}\label{eq:intro-similarity}
 S_{H,A_0,T}
   =V_{\alpha,T}^{-1}\mathcal R_{A_0,T}V_{\alpha,T},
\end{equation}
with scalar time operators acting componentwise. Its operator norm is
bounded uniformly in $T$, while its squared Hilbert-Schmidt norm grows
at most linearly in $T$. This comparison treats all the Hurst regimes
in the same Hilbert-space framework.

\subsection{Results and scope}

Consider stability assumption $\norm{e^{-A_0t}}_{\op}\le\xi_0e^{-\ell_0t}$ for $t\ge0$,
where $\xi_0\ge1$ and $\ell_0>0$.
For $T\ge1$, $x>0$, and each unit vector $v\in\R^d$, we establish
\begin{equation*}
 \PP\!\left(\abs{v^\top(C_T-\E C_T)v}\ge x\right)
 \le 2\exp\!\left\{
 -\frac{Tx^2}{4\Gamma_H(v^\top\E[C_T]v+x)}
 \right\},
 \qquad
 \Gamma = \Gamma_H=\frac{\xi_0^2}{\ell_0^2\sin^2(\pi H)}.
\end{equation*}
The two-sided Hilbert-Schmidt comparison also gives upper and lower
bounds for $\E C_T$. 

The resulting Lasso estimator satisfies an oracle inequality with
leading approximation constant $1+\nu$, for arbitrary $\nu>0$.
For a target with $s_0$ nonzero entries, the prediction and squared
Frobenius errors are bounded by constants times
$s_0\log(d^2/\delta)/T$ with probability at least $1-\delta$.
We specify the constants and the horizon needed for the covariance
event. Under the total-entry sparsity convention used here, a stable
drift has at least $d$ nonzero entries. The sufficient covariance
horizon in the exactly sparse case is consequently of order
$d+\log(1/\delta)$ when the Hurst index and stability bounds are fixed.
We also bound the number of selected entries.

\subsection{Paper organisation}

\Cref{sec:model} defines the model, fundamental martingale transform, and estimators,
and \cref{sec:main-results} states the main results.
\Cref{sec:similarity} develops the fractional operators, establishes
the bounded similarity between the fractional and Brownian operators,
derives operator and Hilbert-Schmidt norm estimates, and concludes
with the construction and Gaussian representation of the process $Q$. \Cref{sec:concentration} proves concentration inequalities and
information bounds, while
\cref{sec:lasso-proofs} gives the estimation proofs.
\Cref{sec:simulation} illustrates the estimation results on simulated
data, with numerical details in \cref{app:sim}. Finally, \Cref{sec:likelihood} contains some auxiliary results concerning the likelihood construction. 

\section{Model and likelihood-based estimation}\label{sec:model}

\subsection{Notation and observation model}

For a positive integer $d$, write $[d]=\{1,\ldots,d\}$. Vectors have
Euclidean norm $\|\cdot\|_2$. For real matrices, $\|\cdot\|_{\op}$,
$\|\cdot\|_F$, $\|\cdot\|_1$, and $\|\cdot\|_{\max}$ denote,
respectively, the Euclidean operator norm, Frobenius norm, sum of
absolute entries, and largest absolute entry. We set
$\langle A,B\rangle_F=\tr(AB^\top)$. The quantity $\|A\|_0$ counts
all nonzero entries of $A$; the same notation for a vector counts its
nonzero coordinates. For $S\subseteq[d]^2$, $A_S$ agrees with $A$
on $S$ and vanishes elsewhere, and $S^c$ is the complement in $[d]^2$.
For symmetric matrices, $B\preceq C$ means that $C-B$ is positive
semidefinite. We use $I_d$ for the identity matrix and $I$ for an
identity operator when its space is specified.

For operators between Hilbert spaces, $\|\cdot\|_{\HS}$ is the
Hilbert-Schmidt norm, and $\|\cdot\|_{S_p}$ is the Schatten $p$-norm,
the $\ell^p$ norm of the singular values. A superscript $(d)$ on a
scalar time operator denotes its componentwise action on $d$ coordinates.
The functions $\Gamma$ and $B$ denote the Gamma and Beta functions.
All logarithms are natural.

Fix a known $H\in(0,1)$ and a dimension $d\ge1$. Let
$W^H=(W^{H,1},\ldots,W^{H,d})^\top$ have independent standard
fractional Brownian coordinates, so that
\[
 \E[W_t^{H,i}W_s^{H,j}]
 =\frac{\delta_{ij}}2
       \bigl(t^{2H}+s^{2H}-|t-s|^{2H}\bigr).
\]
We observe the continuous path on $[0,T]$ of
\begin{equation}\label{eq:model}
 X_t=-\int_0^t A_0X_s\dd s+W_t^H,\qquad X_0=0,
\end{equation}
where $A_0\in\R^{d\times d}$ is unknown. The solution is defined
pathwise by
\begin{equation}\label{eq:pathwise-solution}
 X_t=W_t^H-\int_0^t A_0e^{-A_0(t-s)}W_s^H\dd s.
\end{equation}
It also equals the deterministic Wiener integral
$\int_0^t e^{-A_0(t-s)}\dd W_s^H$. Moreover, the natural filtrations of
$X$ and $W^H$ coincide, and we use their usual
augmentation.

We impose exponential stability of the drift semigroup to control
the propagation of perturbations over long observation horizons.
This condition yields a bound on the $L^2$-operator norm of the
associated Ornstein-Uhlenbeck convolution that is uniform in $T$.
This bound is a key ingredient in establishing
concentration of the empirical information matrix with an exponent
proportional to $T$. We retain explicit semigroup constants to
quantify the dependence of the resulting statistical bounds on
the drift matrix.

\begin{assumption}\label{ass:semigroup}
There exist constants $\xi_0\ge1$ and $\ell_0>0$ such that
\begin{equation}\label{eq:semigroup}
 \|e^{-A_0t}\|_{\op}\le\xi_0e^{-\ell_0t},
 \qquad t\ge0.
\end{equation}
We write $a_0=\|A_0\|_{\op}$.
\end{assumption}

This condition holds for every real matrix whose eigenvalues have
positive real parts, with $\ell_0$ chosen below the smallest real
part when necessary. It allows complex eigenvalues, nonnormality,
and nontrivial Jordan blocks. The constants in our bounds depend on
$H,\xi_0,\ell_0,a_0$. When the dimension varies, statements with
uniform constants require these drift quantities to be controlled
uniformly over the model class.

\subsection{The fundamental martingale and the transformed model}

To obtain a semimartingale representation of the observation,
we use the fundamental martingale associated with the driving
fractional Brownian motion. Define
\begin{equation}\label{eq:fundamental-constants}
 \begin{split}
 \kappa_H
 &=2H\Gamma\bigl(\tfrac32-H\bigr)
       \Gamma\bigl(H+\tfrac12\bigr),\\
 \tau_H
 &=\frac{
       2H\Gamma(3-2H)\Gamma\bigl(H+\tfrac12\bigr)
      }{
       \Gamma\bigl(\tfrac32-H\bigr)
      },\\
 \eta_H
 &=\frac{2-2H}{\tau_H},
 \qquad
 w_t^H=\tau_H^{-1}t^{2-2H}.
 \end{split}
\end{equation}
For $0<s<t\le T$, let
\begin{equation}\label{eq:fundamental-kernel}
 k_H(t,s)
 =\kappa_H^{-1}s^{1/2-H}(t-s)^{1/2-H}.
\end{equation}
The fundamental martingale associated with $W^H$ is
\begin{equation}\label{eq:fundamental-martingale}
 M_t=\int_0^t k_H(t,s)\dd W_s^H,
 \qquad 0\le t\le T.
\end{equation}
The integral is taken componentwise and is understood as a Wiener
integral with a deterministic integrand, defined by completion
in the covariance norm of fractional Brownian motion; see
\citet{Alos2001,Nualart2006}.

For every $H\in(0,1)$, the process $M$ has a continuous version
which is a centered Gaussian martingale satisfying
\[
 \langle M^i,M^j\rangle_t=\delta_{ij}w_t^H,
 \qquad i,j\in[d].
\]
In particular, $w^H$ is the deterministic quadratic variation
of each coordinate, and
\[
 \dd w_t^H=\eta_Ht^{1-2H}\dd t.
\]
Moreover, $M$ and $W^H$ generate the same filtration after
the usual augmentation; see
\citet[Theorems~3.1 and~3.2]{Norros1999}.
By the observation equation and its pathwise solution, this is
also the filtration generated by $X$.

To describe the transformed drift, introduce
\begin{equation}\label{eq:transformed-processes}
 D_t=\int_0^t k_H(t,s)X_s\dd s,
 \qquad
 Q_t=\frac{\dd D_t}{\dd w_t^H}.
\end{equation}
The integral defining $D_t$ is an ordinary time integral.
The derivative defining $Q_t$ is understood componentwise
in the Radon-Nikodym sense.
More precisely, \Cref{op:transfer} proves that the paths of
$D$ are almost surely absolutely continuous with respect
to $w^H$ and that their density admits a predictable version
satisfying
\[
 \E\int_0^T\|Q_t\|_2^2\dd w_t^H<\infty.
\]
We use such a version throughout.

Following \citet[]{Kleptsyna2000}, we introduce
the fundamental semimartingale associated with the observation:
\[
 Z_t=\int_0^t k_H(t,s)\dd X_s,
 \qquad Z_0=0.
\]
For each fixed $t>0$, this integral is defined as the limit
in probability of
\[
 \int_{\varepsilon}^{t-\varepsilon}
       k_H(t,s)\dd X_s,
 \qquad \varepsilon\downarrow0,
 \quad 0<\varepsilon<t/2.
\]
On every truncated interval, the kernel is continuously
differentiable, so the integral is defined pathwise by
integration by parts. The convergence at the endpoints is
justified in the proof of \cref{op:whitening}.
This construction makes $Z_t$ measurable with respect to
the observed path up to time $t$.

Applying \eqref{eq:model} gives a continuous version of $Z$
for which, almost surely for every $t\in[0,T]$,
\begin{equation}\label{eq:transformed-model}
 \begin{aligned}
 D_t&=\int_0^t Q_s\dd w_s^H,\\
 Z_t&=-A_0D_t+M_t
     =-A_0\int_0^t Q_s\dd w_s^H+M_t.
 \end{aligned}
\end{equation}
Consequently, $Z$ is a continuous semimartingale with
differential representation
\[
 \dd Z_t=-A_0Q_t\dd w_t^H+\dd M_t.
\]
When $H=1/2$, we have $k_H(t,s)=1$ and $w_t^H=t$.
The construction then reduces to $M=W^{1/2}$ and $Z=X$,
and we may take $Q=X$.

The process $Q$ is determined up to a
$\PP\otimes\dd w^H$-null set. All subsequent statistics are
independent of the choice of its predictable version.
In addition, \cref{op:transfer} provides a deterministic,
measurable matrix kernel
\[
 \phi_H:[0,T]^2\longrightarrow\R^{d\times d},
\]
with its dependence on $A_0$ and $T$ suppressed in the
notation.
For $\dd w^H$-almost every $t$, the representation
\begin{equation}\label{eq:Q-kernel}
 Q_t=\int_0^t\phi_H(t,r)\dd M_r,
 \qquad
 \int_0^T\int_0^t
       \|\phi_H(t,r)\|_F^2
       \dd w_r^H\dd w_t^H<\infty
\end{equation}
holds in $L^2(\Omega;\R^d)$.
The stochastic integral in \eqref{eq:Q-kernel} is an
It\^o integral with respect to the continuous martingale $M$.

\subsection{Information, likelihood, and the estimator}

Let $\PP_A$ denote the law of the observation path with drift $A$.
Expectations without a subscript are under $\PP_{A_0}$. Define
\begin{equation}\label{eq:information-score}
 \begin{aligned}
 C_T&=\frac1T\int_0^TQ_tQ_t^\top\dd w_t^H,
 &C_T^\circ&=\E C_T,\\
 \widehat S_T&=\frac1T\int_0^T\dd Z_t\,Q_t^\top,
 &\varepsilon_T&=\frac1T\int_0^T\dd M_t\,Q_t^\top.
 \end{aligned}
\end{equation}
The matrices $C_T$ and $\widehat S_T$ are observable and satisfy $\widehat S_T=-A_0C_T+\varepsilon_T$. By \Cref{app:likelihood-ratio} for any candidate matrix
$A\in\R^{d\times d}$, the log likelihood, up to an
$A$-independent term, is
\begin{equation}\label{eq:loglikelihood}
 \ell_T(A)
 =-\int_0^T(AQ_t)^\top\dd Z_t
  -\frac12\int_0^T\|AQ_t\|_2^2\dd w_t^H
\end{equation}
and the normalized negative log likelihood 
\begin{align}
 L_T(A)=-\frac{1}{T}\ell_T(A) = \langle A,\widehat S_T\rangle_F
                  +\frac12\tr(AC_TA^\top).
                  \label{eq:loss}
\end{align}

To encourage sparsity in the estimated drift matrix, we add an
entrywise $\ell^1$ penalty to $L_T$ and define the following estimator.

\begin{definition}
For a penalty parameter $\lambda>0$, a Lasso estimator of $A_0$
is any matrix $\widehat A_\lambda\in\R^{d\times d}$ satisfying
\begin{equation}\label{eq:lasso}
 \widehat A_\lambda
 \in \argmin_{A\in\R^{d\times d}}
       \left\{L_T(A)+\lambda\|A\|_1\right\}.
\end{equation}
\end{definition}

The minimization is over all $d\times d$ real matrices. \Cref{app:positive-definite} shows that $C_T$ is positive definite
almost surely for every fixed $T>0$, so the objective is strictly convex and the minimizer exists and is unique.
The unpenalized estimator is the corresponding maximum
likelihood estimator 
$\widehat A_{\mathrm{MLE}}=-\widehat S_TC_T^{-1}$.

For a matrix $B$, the empirical prediction norm is
\begin{equation}\label{eq:prediction-norm}
 \|BQ\|_{L_T^2}^2
 :=\frac1T\int_0^T\|BQ_t\|_2^2\dd w_t^H
 =\tr(BC_TB^\top).
\end{equation}


In the next section, we establish bounds for $\|(\widehat A_\lambda-A_0)Q\|_{L_T^2}^{2}$
and for the estimation error in the entrywise $\ell^1$
and Frobenius norms.

\section{Main results}\label{sec:main-results}

Throughout this section, the Hurst parameter $H\in(0,1)$ is fixed
and known, and Assumption~\ref{ass:semigroup} holds. We use the following constants:
\begin{equation}\label{stat:constants}
 \Gamma_H
 =\frac{\xi_0^2}{\ell_0^2\sin^2(\pi H)},
 \qquad
 \overline\kappa
 =\frac{\xi_0^2}{2\ell_0\sin^2(\pi H)},
 \qquad
 \underline\kappa
 =\frac{\sin^2(\pi H)(1-e^{-2a_0})}{4a_0}.
\end{equation}
Exponential stability implies $a_0>0$, so these constants are
finite and positive. Their dependence on the dimension is
entirely through $\xi_0$, $\ell_0$, and $a_0$.

\subsection{Concentration of the empirical information}

We first study the fluctuations of the empirical information
matrix $C_T$ around its mean $C_T^\circ$, which is the normalized
Fisher information matrix associated with each row of the drift,
evaluated at $A_0$. The following theorem provides an exponential
deviation bound for these fluctuations in each fixed direction.
This is the main probabilistic ingredient in the subsequent
analysis of the Lasso estimator.

\begin{theorem}
\label{thm:concentration}
For \(T\ge1\) and a unit vector \(v\in\R^d\), let
\(p_{T,v}=v^\top C_T^\circ v\). Then, for every \(x>0\),
\begin{equation}\label{stat:concentration-exact}
 \PP\!\left(\left|v^\top(C_T-C_T^\circ)v\right|\ge x\right)
 \le 2\exp\!\left\{-\frac{Tx^2}
 {4\Gamma_H(p_{T,v}+x)}\right\}.
\end{equation}
For \(T\ge2\), this implies the bound
\begin{equation}\label{stat:concentration-uniform}
 \sup_{\|v\|_2=1}
 \PP\!\left(\left|v^\top(C_T-C_T^\circ)v\right|\ge x\right)
 \le 2\exp\!\left\{-\frac{Tx^2}
 {4\Gamma_H(\overline\kappa+x)}\right\}.
\end{equation}
\end{theorem}

The exponent is linear in the observation horizon for every fixed
\(H\in(0,1)\). The supremum in
\eqref{stat:concentration-uniform} is outside the probability and simultaneous control over a class of directions is further obtained by a
covering argument.

To obtain explicit estimation bounds, we also need deterministic
control of the normalized Fisher information. The next theorem
shows that exponential stability bounds the eigenvalues of
$C_T^\circ$ above and away from zero, uniformly over $T\ge2$.
Together with the preceding concentration result, these bounds
allow us to establish the restricted eigenvalue estimates
required for the analysis of the Lasso estimator.

\begin{theorem}
\label{thm:information}
For every $T\ge2$,
\begin{equation}\label{stat:information-bounds}
 \underline\kappa I_d
 \preceq C_T^\circ
 \preceq \overline\kappa I_d.
\end{equation}
\end{theorem}

Thus exponential stability Assumption~\ref{ass:semigroup} supplies both information bounds throughout
the Hurst range. At \(H=1/2\), the constants in
\eqref{stat:constants} become the corresponding semigroup bounds for
the Brownian model. The factors involving \(\sin(\pi H)\) remain
bounded when \(H\) ranges over a compact subset of \((0,1)\).
The proofs of Theorems~\ref{thm:concentration} and
\ref{thm:information} are given in
Section~\ref{sec:concentration-information}.

\subsection{Restricted eigenvalues properties and martingale control}

For a symmetric \(D\in\R^{d\times d}\) and
\(m\in\{1,\ldots,d\}\), define
\begin{equation}\label{stat:sparse-deviation}
 \Delta_m(D)=
 \sup_{\substack{\|u\|_2=1\\ \|u\|_0\le m}}
       |u^\top Du|,
\end{equation}
where \(\|u\|_0\) counts the nonzero coordinates of \(u\).
In particular, \(\Delta_d(D)=\|D\|_{\op}\). For
\(s\in\{1,\ldots,d^2\}\) and \(c_0>0\), let
\begin{equation}\label{stat:cone}
 \mathcal C(s,c_0)=
 \left\{B\in\R^{d\times d}:
 \|B_{S^c}\|_1\le c_0\|B_S\|_1
 \text{ for some }S\subseteq[d]^2,\ |S|\le s\right\}
\end{equation}
and for \(\delta\in(0,1)\), set
\begin{equation}\label{stat:RE-parameters}
 m_s=\min\{3s,d\},\qquad
 a_{s,c_0}=\frac{\underline\kappa}{2(2+c_0)^2},
 \qquad
 L_m(\delta)=m\log\frac{21ed}{m}+\log\frac4\delta,
\end{equation}
and introduce the event
\begin{equation}\label{stat:RE-event}
 \mathcal D_{s,c_0}
 =\left\{\Delta_{m_s}(C_T-C_T^\circ)\le a_{s,c_0}\right\}.
\end{equation}

\begin{proposition}\label{stat:RE}
Let \(s\in\{1,\ldots,d^2\}\), \(c_0>0\), and \(\delta\in(0,1)\).
If \(T\ge2\) and
\begin{equation}\label{stat:RE-horizon}
 T\ge
 \frac{36\Gamma_H(\overline\kappa+a_{s,c_0})}{a_{s,c_0}^2}
       L_{m_s}(\delta),
\end{equation}
then \(\PP(\mathcal D_{s,c_0})\ge1-\delta/2\). On
\(\mathcal D_{s,c_0}\),
\begin{equation}\label{stat:RE-bound}
 \inf_{B\in\mathcal C(s,c_0)\setminus\{0\}}
 \frac{\|BQ\|_{L_T^2}^2}{\|B\|_F^2}
 \ge\frac{\underline\kappa}{2}.
\end{equation}
\end{proposition}

\begin{proposition}
\label{stat:score}
Under the assumptions of Proposition~\ref{stat:RE}, let
\begin{equation}\label{stat:penalty}
 \lambda\ge4\sqrt{
 \frac{(\overline\kappa+a_{s,c_0})\log(4d^2/\delta)}{T}}.
\end{equation}
Then
\begin{equation}\label{stat:joint-event}
 \PP\!\left(
 \mathcal D_{s,c_0}\cap
 \{\|\varepsilon_T\|_{\max}\le\lambda/2\}\right)\ge1-\delta.
\end{equation}
Moreover, on \(\mathcal D_{s,c_0}\),
\[
 \|C_T\|_{\max}\le\overline\kappa+a_{s,c_0}.
\]
If \(m_s=d\), the same event also satisfies
\(\lambda_{\max}(C_T)\le\overline\kappa+a_{s,c_0}\).
\end{proposition}

\subsection{Oracle inequality and estimation of a sparse drift}

We now combine the preceding bounds on the empirical information
and the martingale term to obtain an oracle inequality for the
Lasso estimator. The result compares its prediction error with
the best trade-off between approximation error and a sparsity
penalty among matrices with at most $s_0$ nonzero entries.

\begin{theorem}\label{stat:oracle}
Fix \(\nu>0\), \(s_0\in\{1,\ldots,d^2\}\), and \(\delta\in(0,1)\).
Suppose that \(T\ge2\), that \eqref{stat:RE-horizon} holds with
\((s,c_0)=(s_0,3+3/\nu)\), and that \(\lambda\) satisfies
\eqref{stat:penalty} for the same pair. With probability at least
\(1-\delta\),
\begin{equation}\label{stat:oracle-bound}
 \|(\widehat A_\lambda-A_0)Q\|_{L_T^2}^2
 \le
 \inf_{\substack{A\in\R^{d\times d}\\ \|A\|_0\le s_0}}
 \left\{(1+\nu)\|(A-A_0)Q\|_{L_T^2}^2
       +\frac{9\lambda^2}{2\underline\kappa}\|A\|_0\right\}.
\end{equation}
\end{theorem}

The inequality holds on a single event for all comparison matrices and the dependence of the horizon on \(\nu\) is specified by
\(c_0=3+3/\nu\).

Now let us consider the exactly sparse case, where the true drift
matrix $A_0$ has at most $s_0$ nonzero entries, so that choosing
$A=A_0$ in the oracle inequality eliminates the approximation
error.

\begin{corollary}\label{stat:exact}
Suppose that \(\|A_0\|_0\le s_0\) and that the assumptions of
Theorem~\ref{stat:oracle} hold with \(\nu=1\), so \(c_0=6\).
With probability at least \(1-\delta\), the following three bounds
hold simultaneously:
\begin{align}
 \|(\widehat A_\lambda-A_0)Q\|_{L_T^2}^2
 &\le\frac{9s_0\lambda^2}{2\underline\kappa},
 \label{stat:prediction}\\
 \|\widehat A_\lambda-A_0\|_F^2
 &\le\frac{9s_0\lambda^2}{\underline\kappa^2},
 \label{stat:Frobenius}\\
 \|\widehat A_\lambda-A_0\|_1
 &\le\frac{12s_0\lambda}{\underline\kappa}.
 \label{stat:l1}
\end{align}
When \(\lambda\) is chosen at equality in \eqref{stat:penalty},
\begin{equation}\label{stat:explicit-error}
 \|\widehat A_\lambda-A_0\|_F^2
 \le
 \frac{144s_0(\overline\kappa+\underline\kappa/128)
       \log(4d^2/\delta)}{\underline\kappa^2 T}.
\end{equation}
\end{corollary}

Finally, the following corollary compares the cardinality of the support
selected by $\widehat A_\lambda$ with the sparsity bound $s_0$
for the true drift matrix $A_0$.

\begin{corollary}\label{stat:support}
Under the assumptions of Corollary~\ref{stat:exact}, on the same event,
\begin{equation}\label{stat:support-bound}
 \|\widehat A_\lambda\|_0
 \le\min\left\{d^2,\,
       \frac{18(\overline\kappa+a_{s_0,6})}{\underline\kappa}s_0
       \right\}.
\end{equation}
\end{corollary}

The proofs of Propositions~\ref{stat:RE}-\ref{stat:score},
Theorem~\ref{stat:oracle}, and
Corollaries~\ref{stat:exact}-\ref{stat:support} are given in
Section~\ref{sec:lasso-proofs}.

\begin{remark}
\label{stat:exact-horizon-remark}
A stable drift is invertible and therefore has at least \(d\) nonzero
entries. Under exact sparsity, \(s_0\ge d\), so \(m_{s_0}=d\) and
\(\mathcal D_{s_0,6}\) controls the full spectral deviation. In
particular,
\begin{equation}\label{stat:exact-complexity}
 L_d(\delta)=d\log(21e)+\log(4/\delta).
\end{equation}
For fixed \(H\) and a drift class with uniformly bounded
\(\xi_0,a_0,\ell_0^{-1}\), the sufficient horizon in
\eqref{stat:RE-horizon} has order \(d+\log(1/\delta)\).
The squared estimation error in \eqref{stat:explicit-error} has order
\(s_0\log(d^2/\delta)/T\).
\end{remark}

For a prescribed accuracy \(\epsilon>0\), choose the penalty at equality
in \eqref{stat:penalty} with \((s,c_0)=(s_0,6)\). Under the
exact-sparsity assumptions and the same restricted-eigenvalue horizon,
\eqref{stat:explicit-error} gives
\(\PP(\|\widehat A_\lambda-A_0\|_F\le\epsilon)\ge1-\delta\) whenever
\begin{equation}\label{stat:accuracy-time}
 T\ge
 \frac{144s_0(\overline\kappa+\underline\kappa/128)
       \log(4d^2/\delta)}{\underline\kappa^2\epsilon^2}.
\end{equation}

\section{Fractional operators and Gaussian representation}
\label{sec:similarity}

In this section we compare the stable convolution on the Cameron-Martin space
of fractional Brownian motion with the same convolution on ordinary
$L^2$.  The comparison constant depends only on the Hurst index.  We first
establish the required fractional factorization, including its domains
and finite-interval inverses, and then pass to the coordinates supplied
by the fundamental martingale.

\subsection{Deterministic control spaces}

Fix $T>0$ and put
\[
 \mathcal L_T=L^2(0,T;\R),\qquad
 \mathcal G_T=L^2([0,T],dw^H;\R),
\]
and
\[
 \beta=H+\tfrac12,\qquad
 \alpha=\abs{H-\tfrac12},\qquad
 \chi_H=\sec(\pi\alpha)=\frac1{\sin(\pi H)}.
\]
A superscript $(d)$ denotes the Hilbert direct sum of $d$ copies.  Let
$\mathcal H_{H,T}$ be the Cameron-Martin space of one scalar component
of $W^H$.  Its covariance description is
\[
 h_Z(t)=\E[W_t^H Z],\qquad
 \norm{h_Z}_{\mathcal H_{H,T}}=\norm Z_{L^2(\Omega)},
\]
where $Z$ ranges over the closed linear span of
$\{W_t^H:0\le t\le T\}$ in $L^2(\Omega)$.  The covariance map is
injective on this span.  In particular,
\begin{equation}
 \abs{h(t)-h(s)}
 \le \abs{t-s}^H\norm h_{\mathcal H_{H,T}},
 \qquad h\in\mathcal H_{H,T}.
 \label{op:CM-embedding}
\end{equation}
We write $C_0[0,T]$ for the continuous functions vanishing at zero.

The canonical Volterra synthesis
$K_{H,T}:\mathcal L_T\to\mathcal H_{H,T}$ is normalized for
$\E[(W_t^H)^2]=t^{2H}$ and it is an isometry onto the Cameron-Martin
space:
\[
 \norm{K_{H,T}f}_{\mathcal H_{H,T}}=\norm f_{\mathcal L_T}.
\]
according to the canonical representation of
\citet[Theorems~2.1 and~3.3]{DecreusefondUstunel1999}.  The coordinates
$f\in\mathcal L_T$ describe deterministic Cameron-Martin paths.

For $\delta>0$ and locally integrable $f$, define the left
Riemann-Liouville integral by
\begin{equation}
 (I_{0+}^{\delta}f)(t)
 =\frac1{\Gamma(\delta)}\int_0^t(t-s)^{\delta-1}f(s)\dd s.
 \label{frac:integral}
\end{equation}
For $0<\alpha<1$, set
$D_{0+}^{\alpha}f=\frac d{dt}I_{0+}^{1-\alpha}f$ and write $M_af(t)=t^af(t)$.  On
$\mathcal D=C_c^\infty(0,\infty)$ define
\begin{equation}
 V_\alpha=D_{0+}^{\alpha}M_\alpha I_{0+}^{\alpha}M_{-\alpha}\qquad \text{and} \qquad
 N_\alpha=M_\alpha D_{0+}^{\alpha}M_{-\alpha}I_{0+}^{\alpha}.
 \label{op:fractional-factors}
\end{equation}
For $\alpha=0$, both operators mean the identity.  Intermediate
functions in these compositions are smooth on $(0,\infty)$, locally
integrable, and zero near the origin.  Global square integrability is
required only of the final bounded extensions proved below.

\subsection{Bounded fractional factors}

For $0<\alpha<1$ and a smooth function $g$ vanishing near zero,
apply Leibniz's integral rule to the integral defining
$I_{0+}^{1-\alpha}g$, truncated at $t-\varepsilon$.
Combining the boundary and integral terms before letting
$\varepsilon\downarrow0$ gives
\begin{equation}
 D_{0+}^{\alpha}g(t)
 =\frac{1}{\Gamma(1-\alpha)}
  \left\{
    t^{-\alpha}g(t)
    +\alpha\int_0^t
       \frac{g(t)-g(s)}{(t-s)^{1+\alpha}}\,\dd s
  \right\}.
 \label{frac:marchaud}
\end{equation}
The passage to the limit is justified by
$g(t)-g(s)=O(t-s)$ as $s\uparrow t$, which reduces the
remaining singularity to the integrable order $(t-s)^{-\alpha}$.
Applying this identity to $pg$ and subtracting $p(t)$ times
the identity for $g$ yields

\begin{equation}
 D_{0+}^{\alpha}(pg)(t)-p(t)D_{0+}^{\alpha}g(t)
 =\frac{\alpha}{\Gamma(1-\alpha)}
   \int_0^t\frac{p(t)-p(s)}{(t-s)^{1+\alpha}}g(s)\dd s.
 \label{frac:product}
\end{equation}
We use this identity with $p(t)=t^{\alpha}$ and $p(t)=t^{-\alpha}$.
The other elementary identity needed below is the beta-integral formula
\begin{equation}
 I_{0+}^{\delta}(t^z)
   =\frac{\Gamma(z+1)}{\Gamma(z+\delta+1)}t^{z+\delta}
 \qquad \text{and} \qquad
 D_{0+}^{\alpha}(t^z)
   =\frac{\Gamma(z+1)}{\Gamma(z+1-\alpha)}t^{z-\alpha}.
 \label{frac:powers}
\end{equation}
All applications of this formula below have convergent defining
integrals and gamma arguments with positive real parts.
For completeness, Fubini's theorem and the beta integral give
$I_{0+}^{\delta}I_{0+}^{\rho}=I_{0+}^{\delta+\rho}$ on locally
integrable inputs for which the integrals are absolute.  Therefore
$D_{0+}^{\alpha}I_{0+}^{\alpha}f
=\frac d{dt}I_{0+}^{1}f=f$ for all $f\in\mathcal D$.  If $g$ is smooth and
zero near the origin, integration by parts also gives
$D_{0+}^{\alpha}g=I_{0+}^{1-\alpha}g'$, and hence
$I_{0+}^{\alpha}D_{0+}^{\alpha}g=I_{0+}^{1}g'=g$.

\begin{lemma}
\label{frac:log-kernels}
Suppose $0<\alpha<1/2$ and set
$b_\alpha=\alpha/[\Gamma(\alpha)\Gamma(1-\alpha)]$.  For
$f\in\mathcal D$,
\begin{align}
 V_\alpha f(t)&=f(t)+\int_0^1K_\alpha(q)f(tq)\dd q,
 \label{frac:V-kernel}\\
 N_\alpha f(t)&=f(t)-\int_0^1L_\alpha(q)f(tq)\dd q,
 \label{frac:N-kernel}
\end{align}
where
\begin{align}
 K_\alpha(q)
 &=b_\alpha q^{-\alpha}\int_q^1
   (1-y^\alpha)(1-y)^{-1-\alpha}(y-q)^{\alpha-1}\dd y,
 \label{frac:K-definition}\\
 L_\alpha(q)
 &=b_\alpha\int_q^1
   (y^{-\alpha}-1)(1-y)^{-1-\alpha}(y-q)^{\alpha-1}\dd y.
 \label{frac:L-definition}
\end{align}
These kernels are nonnegative and satisfy
\begin{equation}
 \int_0^1K_\alpha(q)q^{-1/2}\dd q=\sec(\pi\alpha)-1,
 \qquad
 \int_0^1L_\alpha(q)q^{-1/2}\dd q=1-\cos(\pi\alpha).
 \label{frac:kernel-masses}
\end{equation}
\end{lemma}

\begin{proof}
Take $p(t)=t^\alpha$ and
$g=I_{0+}^{\alpha}M_{-\alpha}f$ in \eqref{frac:product}.
Since $D_{0+}^{\alpha}I_{0+}^{\alpha}M_{-\alpha}f=M_{-\alpha}f$,
\[
 V_\alpha f(t)-f(t)
 =b_\alpha\int_0^t\int_0^s
  (t^\alpha-s^\alpha)(t-s)^{-1-\alpha}
  (s-r)^{\alpha-1}r^{-\alpha}f(r)\dd r\dd s.
\]
The input vanishes near zero, and the difference
$t^\alpha-s^\alpha$ removes the nonintegrable power at $s=t$.
The double integral is therefore absolutely convergent.  Substituting
$s=ty$ and $r=tq$, and reversing the order of integration, proves
\eqref{frac:V-kernel} and \eqref{frac:K-definition}.  Taking instead
$p(t)=t^{-\alpha}$ and $g=I_{0+}^{\alpha}f$ gives
\[
 f(t)-N_\alpha f(t)
 =b_\alpha t^\alpha\int_0^t\int_0^s
  (s^{-\alpha}-t^{-\alpha})(t-s)^{-1-\alpha}
  (s-r)^{\alpha-1}f(r)\dd r\dd s,
\]
which yields \eqref{frac:N-kernel} and \eqref{frac:L-definition}.

Now apply the same calculations to
$f(t)=t^{-1/2}$.  The fractional integrals converge at zero because
$\alpha<1/2$.  Formula \eqref{frac:powers} gives
\[
 V_\alpha(t^{-1/2})
 =\frac{\Gamma(\frac12-\alpha)\Gamma(\frac12+\alpha)}
        {\Gamma(\frac12)^2}t^{-1/2},\qquad
 N_\alpha(t^{-1/2})
 =\frac{\Gamma(\frac12)^2}
        {\Gamma(\frac12-\alpha)\Gamma(\frac12+\alpha)}t^{-1/2}.
\]
and the identities in \eqref{frac:kernel-masses} follow since 
\[
 \Gamma(\tfrac12-\alpha)\Gamma(\tfrac12+\alpha)
   =\frac{\pi}{\cos(\pi\alpha)}\qquad \text{and} \qquad
 \Gamma(\tfrac12)^2=\pi.
\]
\end{proof}

A linear operator on functions of time is called causal if,
for every $t>0$, its output on $(0,t)$ depends only on the input
on that interval. More precisely, inputs that agree almost
everywhere on $(0,t)$ must produce outputs that agree almost
everywhere there. By linearity, this is equivalent to requiring
that an input vanishing almost everywhere on $(0,t)$ produces an
output that also vanishes there. In particular, the output on
$(0,T)$ is independent of how the input is continued beyond $T$,
provided that the continuation belongs to the operator's domain.

\begin{lemma}
\label{op:factors}
\label{frac:mellin}
The operators in \eqref{op:fractional-factors} extend uniquely to
bounded causal operators on $L^2(\R_+)$ and are mutually inverse.
Their causal restrictions $V_{\alpha,T}$ and $N_{\alpha,T}$ to every
$\mathcal L_T$ satisfy
\begin{equation}
 \norm{V_{\alpha,T}}_{\op}\le\sec(\pi\alpha)=\chi_H,
 \qquad \norm{N_{\alpha,T}}_{\op}\le1,
 \qquad
 V_{\alpha,T}N_{\alpha,T}=N_{\alpha,T}V_{\alpha,T}=I.
 \label{op:factor-bounds}
\end{equation}
The same norm bounds hold on the half-line and for the componentwise
operators on the corresponding vector-valued spaces.
\end{lemma}

\begin{proof}
The case $\alpha=0$ is immediate.  For $0<\alpha<1/2$, complexify
$L^2$ and introduce the unitary logarithmic change of variables
\[
 F(x) := (\mathcal Jf)(x)=e^{x/2}f(e^x),\qquad x\in\R.
\]
With $q=e^{-u}$, \eqref{frac:V-kernel} and \eqref{frac:N-kernel} become
\begin{align*}
 (\mathcal J V_\alpha\mathcal J^{-1}F)(x)
 &=F(x)+\int_0^\infty k_\alpha(u)F(x-u)\dd u,
 \qquad k_\alpha(u)=e^{-u/2}K_\alpha(e^{-u}), \\
 (\mathcal J N_\alpha\mathcal J^{-1}F)(x)
 &=F(x)-\int_0^\infty l_\alpha(u)F(x-u)\dd u,
 \qquad l_\alpha(u)=e^{-u/2}L_\alpha(e^{-u}).
\end{align*}
Since $K_\alpha$ and $L_\alpha$ are nonnegative, the change of
variables $q=e^{-u}$ and \eqref{frac:kernel-masses} give
\begin{align*}
 \|k_\alpha\|_{L^1(\mathbb R_+)}
 &=\int_0^\infty e^{-u/2}K_\alpha(e^{-u})\,du
   =\int_0^1K_\alpha(q)q^{-1/2}\,dq
   =\sec(\pi\alpha)-1,\\
 \|l_\alpha\|_{L^1(\mathbb R_+)}
 &=\int_0^\infty e^{-u/2}L_\alpha(e^{-u})\,du
   =\int_0^1L_\alpha(q)q^{-1/2}\,dq
   =1-\cos(\pi\alpha).
\end{align*}
In particular, both kernels are integrable. Extend them by zero
to the negative half-line, retaining the same notation. The
preceding identities can then be written as
\[
 \mathcal J V_\alpha\mathcal J^{-1}F
   =F+k_\alpha*F,
 \qquad
 \mathcal J N_\alpha\mathcal J^{-1}F
   =F-l_\alpha*F,
\]
where $*$ denotes convolution on $\mathbb R$. Young's convolution inequality yields
\begin{align*}
 \|k_\alpha*F\|_{L^2(\mathbb R)}
 &\le \|k_\alpha\|_{L^1(\mathbb R)}
       \|F\|_{L^2(\mathbb R)}
  =\bigl(\sec(\pi\alpha)-1\bigr)\|F\|_{L^2(\mathbb R)},\\
 \|l_\alpha*F\|_{L^2(\mathbb R)}
 &\le \|l_\alpha\|_{L^1(\mathbb R)}
       \|F\|_{L^2(\mathbb R)}
  =\bigl(1-\cos(\pi\alpha)\bigr)\|F\|_{L^2(\mathbb R)}.
\end{align*}
Combining these estimates with the triangle inequality and the
unitarity of $\mathcal J$, we obtain, for every $f\in\mathcal D$,
\begin{align*}
 \|V_\alpha f\|_{L^2(\mathbb R_+)}
 &\le \sec(\pi\alpha)\|f\|_{L^2(\mathbb R_+)},\\
 \|N_\alpha f\|_{L^2(\mathbb R_+)}
 &\le \bigl(2-\cos(\pi\alpha)\bigr)
       \|f\|_{L^2(\mathbb R_+)}.
\end{align*}
Since $\mathcal D$ is dense in $L^2(\mathbb R_+)$, these estimates
give unique bounded extensions of $V_\alpha$ and $N_\alpha$ to
$L^2(\mathbb R_+)$. We retain the same notation for these
extensions. By continuity, their convolution representations
hold for every $F\in L^2(\mathbb R)$.

To prove that the extended operators are mutually inverse and
to obtain the sharper bound for $N_\alpha$, we now compute their
Fourier multipliers. We use the convention
\[
 \widehat F(\xi)
 =\frac{1}{\sqrt{2\pi}}
   \int_{\mathbb R}e^{-i\xi x}F(x)\,dx,
 \qquad F\in L^1(\mathbb R)\cap L^2(\mathbb R),
\]
and extend the Fourier transform to $L^2(\mathbb R)$ by
Plancherel's theorem. The convolution theorem gives, for every $F\in L^2(\mathbb R)$,
\[
 \widehat{\mathcal J V_\alpha\mathcal J^{-1}F}
   =m_\alpha\widehat F,
 \qquad
 \widehat{\mathcal J N_\alpha\mathcal J^{-1}F}
   =n_\alpha\widehat F,
\]
where
\begin{align*}
 m_\alpha(\xi)
 &=1+\int_0^\infty k_\alpha(u)e^{-i\xi u}\,du
   =1+\int_0^1K_\alpha(q)q^{-1/2+i\xi}\,dq,\\
 n_\alpha(\xi)
 &=1-\int_0^\infty l_\alpha(u)e^{-i\xi u}\,du
   =1-\int_0^1L_\alpha(q)q^{-1/2+i\xi}\,dq,
 \qquad \xi\in\mathbb R.
\end{align*}
Both integrals converge absolutely by
\eqref{frac:kernel-masses}. To evaluate these integrals, fix $\xi\in\mathbb R$ and set
$z=-1/2+i\xi$. The fractional expressions defining
$V_\alpha$ and $N_\alpha$ can be evaluated on the function
$t\mapsto t^z$: the smallest real exponent appearing in an
input to a fractional integral is
\[
 \text{Re} (z-\alpha)=-\frac12-\alpha>-1.
\]
The calculations leading to
\eqref{frac:V-kernel} and \eqref{frac:N-kernel} remain valid
for this input. Indeed, the differences of powers remove
the upper-endpoint singularities, and taking absolute values
in the resulting double integrals replaces the input $r^z$
by $r^{-1/2}$. The corresponding integrals were shown to be
finite in the proof of Lemma~\ref{frac:log-kernels}.

Applying \eqref{frac:powers} successively in the defining
fractional compositions therefore gives
\begin{align*}
 1+\int_0^1K_\alpha(q)q^z\,dq
 &=\frac{\Gamma(z+1-\alpha)\Gamma(z+1+\alpha)}
         {\Gamma(z+1)^2},\\
 1-\int_0^1L_\alpha(q)q^z\,dq
 &=\frac{\Gamma(z+1)^2}
         {\Gamma(z+1-\alpha)\Gamma(z+1+\alpha)}.
\end{align*}
Substituting $z=-1/2+i\xi$, we obtain
\begin{equation}
 m_\alpha(\xi)
 =\frac{\Gamma(\frac12-\alpha+i\xi)
          \Gamma(\frac12+\alpha+i\xi)}
         {\Gamma(\frac12+i\xi)^2},
 \qquad
 n_\alpha(\xi)=m_\alpha(\xi)^{-1}.
 \label{op:mellin-symbol}
\end{equation}
Euler's reflection formula and
$\Gamma(\overline z)=\overline{\Gamma(z)}$ yield
\[
 \left|\Gamma\left(\tfrac12+i\xi\right)\right|^2
 =\frac{\pi}{\cosh(\pi\xi)}.
\]
Similarly, pairing the numerator factors with their complex
conjugates gives
\begin{align*}
 &\left|
   \Gamma\left(\tfrac12-\alpha+i\xi\right)
   \Gamma\left(\tfrac12+\alpha+i\xi\right)
  \right|^2\\
 &\qquad=
 \frac{\pi^2}
      {\cos(\pi\alpha-i\pi\xi)\cos(\pi\alpha+i\pi\xi)}
 =
 \frac{\pi^2}
      {\cos^2(\pi\alpha)+\sinh^2(\pi\xi)}.
\end{align*}
Consequently,
\begin{equation}
 |m_\alpha(\xi)|^2
 =\frac{\cosh^2(\pi\xi)}
        {\cos^2(\pi\alpha)+\sinh^2(\pi\xi)}
 =1+\frac{\sin^2(\pi\alpha)}
          {\cos^2(\pi\alpha)+\sinh^2(\pi\xi)}.
 \label{frac:symbol-modulus}
\end{equation}
Since $0<\alpha<1/2$, this implies
\[
 1\le |m_\alpha(\xi)|\le\sec(\pi\alpha),
 \qquad
 |n_\alpha(\xi)|\le1,
 \qquad \xi\in\mathbb R.
\]
Plancherel's theorem and the unitarity of $\mathcal J$
therefore give the half-line bounds
\[
 \|V_\alpha\|_{\mathrm{op}}\le\sec(\pi\alpha),
 \qquad
 \|N_\alpha\|_{\mathrm{op}}\le1.
\]
Moreover, the identity $m_\alpha n_\alpha=1$ implies
\[
 V_\alpha N_\alpha=N_\alpha V_\alpha=I
 \qquad\text{on }L^2(\mathbb R_+).
\]

The kernels $k_\alpha$ and $l_\alpha$ are real, so the
convolution representations show that both operators preserve
real-valued functions. Hence the preceding conclusions also
hold on the real $L^2$ space.

These representations also imply causality. Indeed, if
$f\in L^2(\mathbb R_+)$ vanishes almost everywhere on
$(0,t_0)$ for some $t_0>0$, then
$F=\mathcal Jf$ vanishes almost everywhere on
$(-\infty,\log t_0)$. Since the convolution kernels vanish
on the negative half-line, the functions
$F+k_\alpha*F$ and $F-l_\alpha*F$ vanish on the same interval.
Transforming back by $\mathcal J^{-1}$ shows that
$V_\alpha f$ and $N_\alpha f$ vanish almost everywhere on
$(0,t_0)$. Thus both extended operators are causal.

We now pass to a finite interval. For $T>0$, let
\[
 E_T:L^2(0,T)\longrightarrow L^2(\mathbb R_+),
 \qquad
 P_T:L^2(\mathbb R_+)\longrightarrow L^2(0,T)
\]
denote extension by zero and restriction, respectively, and
define
\[
 V_{\alpha,T}=P_TV_\alpha E_T,
 \qquad
 N_{\alpha,T}=P_TN_\alpha E_T.
\]
These operators are causal and agree with the fractional
compositions in \eqref{op:fractional-factors} on
$C_c^\infty(0,T)$. Since $E_T$ is an isometry and $P_T$
is a contraction, the half-line estimates imply
\[
 \|V_{\alpha,T}\|_{\mathrm{op}}
 \le\sec(\pi\alpha)=\chi_H,
 \qquad
 \|N_{\alpha,T}\|_{\mathrm{op}}\le1.
\]
In particular, these bounds are uniform in $T$.

Causality gives
\[
 P_TV_\alpha=P_TV_\alpha E_TP_T,
 \qquad
 P_TN_\alpha=P_TN_\alpha E_TP_T.
\]
Using these identities together with $P_TE_T=I$, we obtain
\begin{align*}
 V_{\alpha,T}N_{\alpha,T}
 &=P_TV_\alpha E_TP_TN_\alpha E_T\\
 &=P_TV_\alpha N_\alpha E_T
  =P_TE_T=I,\\
 N_{\alpha,T}V_{\alpha,T}
 &=P_TN_\alpha E_TP_TV_\alpha E_T\\
 &=P_TN_\alpha V_\alpha E_T
  =P_TE_T=I.
\end{align*}
Thus the finite-interval operators are mutually inverse.

Finally, the same bounds hold for the componentwise
operators. Indeed, for either scalar operator $B$ and a
vector-valued input $f=(f_1,\ldots,f_d)$,
\[
 \|B^{(d)}f\|_2^2
 =\sum_{j=1}^d\|Bf_j\|_2^2
 \le\|B\|_{\mathrm{op}}^2
      \sum_{j=1}^d\|f_j\|_2^2.
\]
Causality and the inverse identities also hold componentwise.
\end{proof}

\subsection{The canonical factorization}

We now connect the fractional operators introduced above with
the canonical Volterra representation of fractional Brownian
motion. The following proposition expresses $K_{H,T}$ in terms
of the Riemann-Liouville integral $I_{0+}^{\beta}$ and the bounded
invertible operator $V_{\alpha,T}$. This factorization identifies
the Cameron-Martin space as $I_{0+}^{\beta}\mathcal L_T$ and
allows us to compare the Cameron-Martin norm of
$I_{0+}^{\beta}f$ with the $L^2$ norm of $f$, with constants
depending only on $H$.

\begin{proposition}
\label{frac:factor}
For every $H\in(0,1)$ and $T>0$,
\begin{equation}
 K_{H,T}=\mathfrak c_H I_{0+}^{\beta}V_{\alpha,T},
 \qquad
 \mathfrak c_H=\bigl\{\Gamma(2H+1)\sin(\pi H)\bigr\}^{1/2}.
 \label{op:canonical-factor}
\end{equation}
The identity holds as an equality of bounded maps from $\mathcal L_T$
to $C_0[0,T]$.  In particular,
$\mathcal H_{H,T}=I_{0+}^{\beta}\mathcal L_T$ as sets, and
\begin{equation}
 \frac{\cos(\pi\alpha)}{\mathfrak c_H}\norm f_{\mathcal L_T}
 \le\norm{I_{0+}^{\beta}f}_{\mathcal H_{H,T}}
 \le\frac1{\mathfrak c_H}\norm f_{\mathcal L_T}.
 \label{frac:CM-norm-comparison}
\end{equation}
\end{proposition}

\begin{proof}
The canonical fractional-integral formulas of
\citet[Theorem~2.1]{DecreusefondUstunel1999}, transferred from $[0,1]$
to $[0,T]$ by scaling and normalization, read
\begin{equation}
 K_{H,T}=\mathfrak c_H
 \begin{cases}
 I_{0+}^{1-2\alpha}M_\alpha I_{0+}^{\alpha}M_{-\alpha},
      & H<1/2,\\[1mm]
 I_{0+}^{1}M_\alpha I_{0+}^{\alpha}M_{-\alpha},
      & H>1/2.
 \end{cases}
 \label{frac:canonical-piecewise}
\end{equation}
For $f\in C_c^\infty(0,T)$, the function
$M_\alpha I_{0+}^{\alpha}M_{-\alpha}f$ vanishes near zero and
\[
 I_{0+}^{\beta}D_{0+}^{\alpha}
   M_\alpha I_{0+}^{\alpha}M_{-\alpha}f
 =I_{0+}^{\beta-\alpha}
   M_\alpha I_{0+}^{\alpha}M_{-\alpha}f.
\]
Now $\beta-\alpha=2H=1-2\alpha$ when $H<1/2$, and
$\beta-\alpha=1$ when $H>1/2$.  Thus
\eqref{frac:canonical-piecewise} proves
\eqref{op:canonical-factor} for all $f\in C_c^\infty(0,T)$. 

We next extend the factorization from $C_c^\infty(0,T)$
to all functions in $\mathcal L_T$. Since $\beta=H+1/2>1/2$,
the Cauchy-Schwarz inequality gives, for every
$f\in\mathcal L_T$ and $t\in[0,T]$,
\[
 \begin{aligned}
 \left|(I_{0+}^{\beta}f)(t)\right|
 &\le
 \frac{1}{\Gamma(\beta)}
 \left(\int_0^t(t-s)^{2\beta-2}\,ds\right)^{1/2}
 \|f\|_{\mathcal L_T}\\
 &=
 \frac{t^{\beta-1/2}}
      {\Gamma(\beta)\sqrt{2\beta-1}}
 \|f\|_{\mathcal L_T}.
 \end{aligned}
\]
In particular,
\[
 \|I_{0+}^{\beta}f\|_\infty
 \le
 \frac{T^{\beta-1/2}}
      {\Gamma(\beta)\sqrt{2\beta-1}}
 \|f\|_{\mathcal L_T}.
\]
This estimate also shows that
$(I_{0+}^{\beta}f)(t)\to0$ as $t\downarrow0$.

For $f\in C_c^\infty(0,T)$, continuity of the fractional
integral follows by substituting $s=tr$ in its defining
integral and applying dominated convergence. For a general
$f\in\mathcal L_T$, choose
$f_n\in C_c^\infty(0,T)$ with $f_n\to f$ in $\mathcal L_T$.
The preceding estimate gives
\[
 \|I_{0+}^{\beta}f_n-I_{0+}^{\beta}f\|_\infty
 \le
 \frac{T^{\beta-1/2}}
      {\Gamma(\beta)\sqrt{2\beta-1}}
 \|f_n-f\|_{\mathcal L_T}
 \longrightarrow0.
\]
Thus $I_{0+}^{\beta}f$ is a uniform limit of continuous
functions vanishing at zero. Consequently,
\[
 I_{0+}^{\beta}:\mathcal L_T\longrightarrow C_0[0,T]
\]
is a bounded linear map.

The canonical Volterra operator is also bounded as a map
into $C_0[0,T]$. Indeed, its isometry onto
$\mathcal H_{H,T}$ and \eqref{op:CM-embedding} imply
\[
 \|K_{H,T}f\|_\infty
 \le T^H\|K_{H,T}f\|_{\mathcal H_{H,T}}
 =T^H\|f\|_{\mathcal L_T}.
\]
Moreover, Lemma~\ref{op:factors} shows that
$V_{\alpha,T}$ is bounded on $\mathcal L_T$.
Hence both sides of the proposed factorization are bounded
maps from $\mathcal L_T$ into $C_0[0,T]$.

For an arbitrary $f\in\mathcal L_T$, take
$f_n\in C_c^\infty(0,T)$ converging to $f$ in $\mathcal L_T$.
Then
\[
 \begin{aligned}
 K_{H,T}f_n
 &\longrightarrow K_{H,T}f,\\
 \mathfrak c_H I_{0+}^{\beta}V_{\alpha,T}f_n
 &\longrightarrow
 \mathfrak c_H I_{0+}^{\beta}V_{\alpha,T}f
 \end{aligned}
\]
uniformly on $[0,T]$. Since the two expressions are equal
for every $n$, their limits are equal. This proves
\eqref{op:canonical-factor} on all of $\mathcal L_T$.

We now identify the Cameron-Martin space. If
$h\in\mathcal H_{H,T}$, the surjectivity of $K_{H,T}$
provides $g\in\mathcal L_T$ such that $h=K_{H,T}g$.
The factorization gives
\[
 h=I_{0+}^{\beta}
       \bigl(\mathfrak c_H V_{\alpha,T}g\bigr)
 \in I_{0+}^{\beta}\mathcal L_T.
\]
Conversely, let $f\in\mathcal L_T$. Since
$V_{\alpha,T}N_{\alpha,T}=I$, the same factorization yields
\[
 \begin{aligned}
 K_{H,T}
   \bigl(\mathfrak c_H^{-1}N_{\alpha,T}f\bigr)
 &=I_{0+}^{\beta}
      V_{\alpha,T}N_{\alpha,T}f\\
 &=I_{0+}^{\beta}f.
 \end{aligned}
\]
Therefore $I_{0+}^{\beta}f\in\mathcal H_{H,T}$, and
\[
 \mathcal H_{H,T}
 =I_{0+}^{\beta}\mathcal L_T
\]
as sets.

The preceding representation also gives the exact
Cameron-Martin norm. Using the isometry of $K_{H,T}$,
we obtain
\[
 \begin{aligned}
 \|I_{0+}^{\beta}f\|_{\mathcal H_{H,T}}
 &=
 \left\|
 K_{H,T}
   \bigl(\mathfrak c_H^{-1}N_{\alpha,T}f\bigr)
 \right\|_{\mathcal H_{H,T}}\\
 &=
 \mathfrak c_H^{-1}
 \|N_{\alpha,T}f\|_{\mathcal L_T}.
 \end{aligned}
\]
The upper bound in \eqref{frac:CM-norm-comparison}
now follows from
$\|N_{\alpha,T}\|_{\mathrm{op}}\le1$.
For the lower bound, the inverse identity and the bound
for $V_{\alpha,T}$ give
\[
 \begin{aligned}
 \|f\|_{\mathcal L_T}
 &=\|V_{\alpha,T}N_{\alpha,T}f\|_{\mathcal L_T}\\
 &\le
 \sec(\pi\alpha)
 \|N_{\alpha,T}f\|_{\mathcal L_T}.
 \end{aligned}
\]
Combining these estimates with the exact norm formula proves
\eqref{frac:CM-norm-comparison}.

Finally, when $H=1/2$, we have $\alpha=0$, $\beta=1$,
and $\mathfrak c_H=1$. In this case,
\[
 K_{1/2,T}=I_{0+}^{1},
 \qquad
 V_{0,T}=N_{0,T}=I,
\]
so both the factorization and the norm comparison hold
directly.
\end{proof}


\begin{remark}
The operator norms of the fractional factors are independent
of the observation horizon. To see this directly, define
\[
 (\mathcal D_Tf)(u)=\sqrt T\,f(Tu),
 \qquad 0<u<1.
\]
The map $\mathcal D_T:\mathcal L_T\to\mathcal L_1$ is
unitary, since
\[
 \|\mathcal D_Tf\|_{\mathcal L_1}^2
 =\int_0^1T|f(Tu)|^2\,du
 =\int_0^T|f(t)|^2\,dt,
\]
and its inverse is
\[
 (\mathcal D_T^{-1}g)(t)
 =T^{-1/2}g(t/T),
 \qquad 0<t<T.
\]

For $0<\alpha<1/2$ and $g\in C_c^\infty(0,1)$,
the integral representation \eqref{frac:V-kernel} gives
\[
 \begin{aligned}
 &(\mathcal D_TV_{\alpha,T}\mathcal D_T^{-1}g)(u)\\
 &\quad=
 \sqrt T\left[
 T^{-1/2}g(u)
 +\int_0^1K_\alpha(q)T^{-1/2}g(uq)\,dq
 \right]\\
 &\quad=
 g(u)+\int_0^1K_\alpha(q)g(uq)\,dq\\
 &\quad=(V_{\alpha,1}g)(u).
 \end{aligned}
\]
The same calculation using \eqref{frac:N-kernel} yields
the corresponding identity for $N_{\alpha,T}$.
Boundedness and density therefore give
\[
 \mathcal D_TV_{\alpha,T}\mathcal D_T^{-1}
 =V_{\alpha,1},
 \qquad
 \mathcal D_TN_{\alpha,T}\mathcal D_T^{-1}
 =N_{\alpha,1}
\]
on $\mathcal L_1$. For $\alpha=0$, these identities are
immediate. Since $\mathcal D_T$ is unitary, it follows that
\[
 \|V_{\alpha,T}\|_{\mathrm{op}}
 =\|V_{\alpha,1}\|_{\mathrm{op}},
 \qquad
 \|N_{\alpha,T}\|_{\mathrm{op}}
 =\|N_{\alpha,1}\|_{\mathrm{op}}.
\]

\end{remark}


\subsection{Fundamental-martingale coordinates}

For $g\in\mathcal G_T^{(d)}$, define
\[
 I_M(g)=\sum_{j=1}^d\int_0^Tg_j(s)\dd M_s^j.
\]
This is an isonormal Gaussian map: its covariance is the inner product
of $\mathcal G_T^{(d)}$.  The fundamental-martingale representation implies, for each $t\le T$, equality of the
closed scalar Gaussian spans
\begin{equation}
 \overline{\operatorname{span}}\{M_s:0\le s\le t\}
 =\overline{\operatorname{span}}\{W_s^H:0\le s\le t\}.
 \label{op:equal-past-spans}
\end{equation}
The closures are in $L^2(\Omega)$; see
\citet[Theorem~3.2]{Norros1999}.  

\begin{lemma}
\label{op:whitening}
There is a unitary map
$\mathcal W_{H,T}:\mathcal H_{H,T}\to\mathcal G_T$
whose inverse is characterized by
\begin{equation}
 (\mathcal W_{H,T}^{-1}g)(t)
   =\E[W_t^H I_M(g)],
 \qquad g\in\mathcal G_T,\quad 0\le t\le T.
 \label{op:control-map}
\end{equation}
For every $t\in[0,T]$, both directions preserve equality of
inputs on $[0,t]$, with equality in $\mathcal G_T$ understood
$dw^H$-almost everywhere. If
$h\in\mathcal H_{H,T}\cap C^1[0,T]$, then
\begin{equation}
 \int_0^t k_H(t,s)h'(s)\dd s
   =\int_0^t(\mathcal W_{H,T}h)(s)\dd w_s^H,
 \qquad 0\le t\le T.
 \label{op:control-transform}
\end{equation}
All statements extend componentwise.
\end{lemma}

\begin{proof}
We prove the scalar statement, writing $W^H$ and $M$ for
corresponding scalar coordinates. The It\^o isometry identifies
$\mathcal G_T$ with the closed Gaussian span of $M$. By
\eqref{op:equal-past-spans} and the covariance description of
$\mathcal H_{H,T}$, the right-hand side of
\eqref{op:control-map} defines a unitary map from
$\mathcal G_T$ onto $\mathcal H_{H,T}$. Its inverse is
$\mathcal W_{H,T}$.

Suppose that $g=0$ $dw^H$-almost everywhere on $[0,t]$.
Then $I_M(g)$ is orthogonal to every $M_s$ with $s\le t$,
and hence, by \eqref{op:equal-past-spans}, to every $W_s^H$
with $s\le t$. Thus $\mathcal W_{H,T}^{-1}g$ vanishes on
$[0,t]$. 

Conversely, if this path vanishes on $[0,t]$,
then $I_M(g)$ is orthogonal to the common closed Gaussian
span in \eqref{op:equal-past-spans}. In particular,
\[
 \int_0^s g(r)\dd w_r^H
   =\E[M_s I_M(g)]
   =0,
 \qquad 0\le s\le t,
\]
and it follows that $g=0$ $dw^H$-almost everywhere on $[0,t]$.
Applying these arguments to differences proves the asserted
preservation of equality in both directions.

Now let $h\in\mathcal H_{H,T}\cap C^1[0,T]$, set
$g=\mathcal W_{H,T}h$, and write $\zeta=I_M(g)$. By
\eqref{op:control-map},
\[
 h(s)=\E[W_s^H\zeta],
 \qquad 0\le s\le T.
\]
We first establish the covariance identity
\begin{equation}
 \E[M_t\zeta]
   =\int_0^t k_H(t,s)h'(s)\dd s.
 \label{op:whitening-pairing}
\end{equation}
The case $t=0$ is immediate, so fix $t\in(0,T]$.

For $H<1/2$, put $\alpha=1/2-H$. As a function of
$s\in[0,t]$,
\[
 k_H(t,s)=\kappa_H^{-1}s^\alpha(t-s)^\alpha
\]
is absolutely continuous, vanishes at both endpoints, and
has integrable derivative. Summation by parts for step
approximations, followed by passage to the limit in
$L^2(\Omega)$, therefore gives
\[
 M_t
   =-\int_0^t\partial_s k_H(t,s)W_s^H\dd s.
\]
The limit is justified by the absolute integrability of
$\partial_s k_H(t,s)$ and the continuity of $W^H$ in
$L^2(\Omega)$. Taking covariance with $\zeta$ and then
integrating by parts against $h$ yields
\[
 \E[M_t\zeta]
   =-\int_0^t\partial_s k_H(t,s)h(s)\dd s
   =\int_0^t k_H(t,s)h'(s)\dd s,
\]
which proves \eqref{op:whitening-pairing} in this case.

For $H>1/2$, put $\alpha=H-1/2\in(0,1/2)$. For a real
step function $f$ on $[0,t]$, differentiating the covariance
of $W^H$ gives
\begin{equation}
 \E\left[
   \left(\int_0^t f(s)\dd W_s^H\right)^2
 \right]
 =
 H(2H-1)\int_0^t\int_0^t
 f(s)f(r)\abs{s-r}^{2H-2}\dd r\dd s.
 \label{op:Gaussian-integrand-norm}
\end{equation}
Since $(s,r)\mapsto\abs{s-r}^{2H-2}$ is integrable on
$[0,t]^2$, uniformly bounded step approximations converging
almost everywhere to a bounded piecewise continuous function
give a Cauchy sequence of Wiener integrals in $L^2(\Omega)$.
Dominated convergence shows that their limit also satisfies
\eqref{op:Gaussian-integrand-norm}. We use this construction
for the bounded kernels below.

For $0<\varepsilon<t/2$, define
\[
 k_{t,\varepsilon}(s)
   =k_H(t,s)\mathbf1_{[\varepsilon,t-\varepsilon]}(s),
 \qquad
 M_t^\varepsilon
   =\int_0^t k_{t,\varepsilon}(s)\dd W_s^H.
\]
We will show that $M_t^\varepsilon$ converges in
$L^2(\Omega)$ as $\varepsilon\downarrow0$. Throughout this
argument, $C_H$ denotes a finite positive constant depending
only on $H$, whose value may change from one occurrence to
the next.

The identity
\begin{equation}
 \int_0^\varepsilon\int_0^\varepsilon
 s^{-\alpha}r^{-\alpha}\abs{s-r}^{2\alpha-1}\dd r\dd s
 =
 2B(1-\alpha,2\alpha)\varepsilon
 \label{op:corner-beta}
\end{equation}
follows by symmetry and the substitution $r=su$ on the
triangle $0<r<s<\varepsilon$, where $B$ denotes the beta
function. Indeed, the powers of $s$ cancel, leaving
\[
 2\int_0^\varepsilon\dd s
   \int_0^1u^{-\alpha}(1-u)^{2\alpha-1}\dd u.
\]

Let $0<\delta<\varepsilon<t/2$. Since
\[
 k_H(t,s)=\kappa_H^{-1}s^{-\alpha}(t-s)^{-\alpha}
\]
and $t-s,t-r\ge t/2$ for $s,r\in(0,\varepsilon)$,
\eqref{op:Gaussian-integrand-norm} and
\eqref{op:corner-beta} give
\[
 \begin{aligned}
 \E\left[
   \left(\int_\delta^\varepsilon
     k_H(t,s)\dd W_s^H\right)^2
 \right]
 &\le
 \frac{2^{2\alpha}H(2H-1)}{\kappa_H^2}
 t^{-2\alpha}
 \int_0^\varepsilon\int_0^\varepsilon
 s^{-\alpha}r^{-\alpha}
 \abs{s-r}^{2\alpha-1}\dd r\dd s \\
 &\le C_Ht^{-2\alpha}\varepsilon.
 \end{aligned}
\]
Reflection about $t/2$ gives the same estimate for the
integral over $(t-\varepsilon,t-\delta)$. Moreover,
\[
 M_t^\delta-M_t^\varepsilon
 =
 \int_\delta^\varepsilon k_H(t,s)\dd W_s^H
 +
 \int_{t-\varepsilon}^{t-\delta}k_H(t,s)\dd W_s^H.
\]
Using $\E|U+V|^2\le2\E|U|^2+2\E|V|^2$, we obtain
\[
 \E\abs{M_t^\delta-M_t^\varepsilon}^2
 \le C_Ht^{-2\alpha}\varepsilon.
\]
Consequently, $(M_t^\varepsilon)_{\varepsilon>0}$ is Cauchy
in $L^2(\Omega)$. Its limit is the deterministic Wiener
integral of $k_H(t,\cdot)$ obtained by extending the
bounded-cutoff integrals in $L^2(\Omega)$, and hence is
the fundamental martingale $M_t$. Letting
$\delta\downarrow0$ in the preceding estimate yields
\begin{equation}
 \E\abs{M_t-M_t^\varepsilon}^2
 \le C_Ht^{-2\alpha}\varepsilon.
 \label{op:endpoint-Gaussian-bound}
\end{equation}

For $0\le a<b\le t$, the identity
$h(s)=\E[W_s^H\zeta]$ gives
\[
 \E[(W_b^H-W_a^H)\zeta]
   =h(b)-h(a)
   =\int_a^b h'(s)\dd s.
\]
By linearity this implies, for step functions $f$,
\[
 \E\left[
   \left(\int_0^t f(s)\dd W_s^H\right)\zeta
 \right]
 =
 \int_0^t f(s)h'(s)\dd s.
\]
Applying the bounded step approximation described above to
$k_{t,\varepsilon}$ gives
\[
 \E[M_t^\varepsilon\zeta]
 =
 \int_0^t k_{t,\varepsilon}(s)h'(s)\dd s.
\]
By \eqref{op:endpoint-Gaussian-bound} and Cauchy-Schwarz,
\[
 \abs{\E[(M_t^\varepsilon-M_t)\zeta]}
 \le
 \left(\E\abs{M_t^\varepsilon-M_t}^2\right)^{1/2}
 \left(\E\zeta^2\right)^{1/2}
 \longrightarrow0.
\]
On the deterministic side, reflection and the bound
$(t-s)^{-\alpha}\le2^\alpha t^{-\alpha}$ on
$(0,\varepsilon)$ give
\[
 \begin{aligned}
 &\abs{
   \int_0^t
   \bigl(k_H(t,s)-k_{t,\varepsilon}(s)\bigr)
   h'(s)\dd s
 } \\
 &\qquad\le
 \frac{2^{\alpha+1}}{\kappa_H(1-\alpha)}
 \norm{h'}_\infty
 t^{-\alpha}\varepsilon^{1-\alpha}
 \longrightarrow0.
 \end{aligned}
\]
Passing to the limit therefore proves
\eqref{op:whitening-pairing} for $H>1/2$.

For $H=1/2$, we have $k_H(t,s)=1$ and $M_t=W_t^{1/2}$.
Since $h(0)=0$, both sides of
\eqref{op:whitening-pairing} equal $h(t)$.

Finally, $M_t=I_M(\mathbf1_{[0,t]})$, so the martingale
isometry gives
\[
 \E[M_t\zeta]
 =
 \E[I_M(\mathbf1_{[0,t]})I_M(g)]
 =
 \int_0^t g(s)\dd w_s^H.
\]
Combining this with \eqref{op:whitening-pairing} and
$g=\mathcal W_{H,T}h$ proves
\eqref{op:control-transform} for every $t\in[0,T]$.
Applying the scalar argument to each coordinate proves
the componentwise statements.
\end{proof}

\subsection{Bounds for the transformed Ornstein–Uhlenbeck operator}

For $A=A_0$ in Assumption~\ref{ass:semigroup}, define the stable convolution
\begin{equation}
 (\mathcal R_{A_0,T}f)(t)=\int_0^t e^{-A_0(t-s)}f(s)\dd s.
 \label{op:resolvent}
\end{equation}
It acts both on $\mathcal L_T^{(d)}$ and on continuous vector
paths.  Young's inequality gives
\begin{equation}
 \norm{\mathcal R_{A_0,T}}_{\op}
 \le\int_0^\infty\norm{e^{-A_0u}}_{\op}\dd u
 \le\frac{\xi_0}{\ell_0}.
 \label{op:young}
\end{equation}
For $v\in\R^d$, let $\pi_v f(t)=v^\top f(t)$ and
$R_{T,v}=\pi_v\mathcal R_{A_0,T}$.

\begin{theorem}
\label{op:similarity}
The operator $\mathcal R_{A_0,T}$ maps
$\mathcal H_{H,T}^{(d)}$ continuously into itself.  The causal
operator
\[
 \mathcal A_T
  =\mathcal W_{H,T}^{(d)}\mathcal R_{A_0,T}
       (\mathcal W_{H,T}^{(d)})^{-1}
 \quad\hbox{on }\mathcal G_T^{(d)}
\]
has the representation
\begin{equation}
 \mathcal A_T=U_{H,T}^{(d)}S_{H,A_0,T}(U_{H,T}^{(d)})^{-1},
 \qquad
 S_{H,A_0,T}=N_{\alpha,T}^{(d)}
              \mathcal R_{A_0,T}V_{\alpha,T}^{(d)},
 \label{op:similarity-identity}
\end{equation}
where $U_{H,T}=\mathcal W_{H,T}K_{H,T}$ is a unitary map from
$\mathcal L_T$ to $\mathcal G_T$.  For
$\mathcal A_{T,v}=\pi_v\mathcal A_T$,
\begin{equation}
 \mathcal A_{T,v}=U_{H,T}S_{T,v}(U_{H,T}^{(d)})^{-1},
 \qquad
 S_{T,v}=N_{\alpha,T}R_{T,v}V_{\alpha,T}^{(d)}.
 \label{op:directional-similarity}
\end{equation}
\end{theorem}

\begin{proof}
The scalar convolution $I_{0+}^{\beta}$ commutes with
$\mathcal R_{A_0,T}$.  On a finite time triangle the fractional
kernel is integrable and the matrix exponential is bounded, so Fubini
proves this first for smooth inputs.  Both convolutions are bounded
on $\mathcal L_T$, and density gives the identity for every $L^2$
input.  Using \eqref{op:canonical-factor} and
\eqref{op:factor-bounds}, we obtain, for
$f\in\mathcal L_T^{(d)}$,
\begin{align*}
 \mathcal R_{A_0,T}K_{H,T}^{(d)}f
 &=\mathfrak c_H I_{0+}^{\beta}
       \mathcal R_{A_0,T}V_{\alpha,T}^{(d)}f\\
 &=K_{H,T}^{(d)}N_{\alpha,T}^{(d)}
       \mathcal R_{A_0,T}V_{\alpha,T}^{(d)}f.
\end{align*}
The last expression belongs to $\mathcal H_{H,T}^{(d)}$ and has
Cameron-Martin norm at most
$\chi_H\xi_0\ell_0^{-1}\norm f_{\mathcal L_T^{(d)}}$.
This proves invariance of the Cameron-Martin space and justifies the
identity
\begin{equation}
 (K_{H,T}^{(d)})^{-1}\mathcal R_{A_0,T}K_{H,T}^{(d)}
 =N_{\alpha,T}^{(d)}\mathcal R_{A_0,T}V_{\alpha,T}^{(d)}.
 \label{op:canonical-similarity}
\end{equation}
In particular, the inverse $K_{H,T}^{-1}$ is applied only to paths
already proved to be in its domain.  The scalar normalization
$\mathfrak c_H$ cancels in this identity.

Both factors of $U_{H,T}$ are unitary onto their target spaces.
Conjugating \eqref{op:canonical-similarity} by $U_{H,T}^{(d)}$
proves \eqref{op:similarity-identity}. The componentwise action of the time operators allows projection
onto $v$ to be performed before or after their application,
which proves
\eqref{op:directional-similarity}.  Finally, causality of
$\mathcal W_{H,T}$, its inverse, and $\mathcal R_{A_0,T}$ proves
causality of $\mathcal A_T$.
\end{proof}

\begin{corollary}
\label{op:bounds}
For every $T>0$ and every unit vector $v\in\R^d$,
\begin{align}
 \chi_H^{-1}\norm{R_{T,v}}_{\op}
 &\le\norm{\mathcal A_{T,v}}_{\op}
 \le\chi_H\norm{R_{T,v}}_{\op}
 \le\frac{\xi_0}{\ell_0\sin(\pi H)},
 \label{op:op-comparison}\\
 \chi_H^{-1}\norm{R_{T,v}}_{\HS}
 &\le\norm{\mathcal A_{T,v}}_{\HS}
 \le\chi_H\norm{R_{T,v}}_{\HS},
 \label{op:HS-comparison}\\
 \norm{R_{T,v}}_{\HS}^2
 &=\int_0^T(T-u)\norm{e^{-A_0^\top u}v}_2^2\dd u
 \le\frac{\xi_0^2T}{2\ell_0}.
 \label{op:brownian-HS}
\end{align}
Moreover,
\begin{equation}
 \norm{\mathcal A_T}_{\HS}^2
 \le\frac{d\xi_0^2T}{2\ell_0\sin^2(\pi H)}.
 \label{op:full-HS}
\end{equation}
\end{corollary}

\begin{proof}
Unitary invariance reduces the estimates for $\mathcal A_{T,v}$ to
those for $S_{T,v}$ in \eqref{op:directional-similarity}.
The upper comparisons follow from \eqref{op:factor-bounds}.
Since $R_{T,v}$ has a square-integrable kernel, as verified below,
it is a Hilbert-Schmidt operator and 
\[
 \begin{aligned}
 \norm{S_{T,v}}_{\HS}
 &\le
 \norm{N_{\alpha,T}}_{\op}
 \norm{R_{T,v}}_{\HS}
 \norm{V_{\alpha,T}^{(d)}}_{\op}\\
 &\le \chi_H\norm{R_{T,v}}_{\HS}.
 \end{aligned}
\]
Conversely,
\[
 R_{T,v}=V_{\alpha,T}S_{T,v}N_{\alpha,T}^{(d)},
\]
so each norm of $R_{T,v}$ is at most $\chi_H$ times the same norm
of $S_{T,v}$.  This gives the lower comparisons.  The last operator
bound follows from \eqref{op:young}.

The integral kernel of $R_{T,v}$ is
$\mathbf1_{\{s<t\}}v^\top e^{-A_0(t-s)}$.  Hence
\[
 \norm{R_{T,v}}_{\HS}^2
 =\int_0^T\int_0^t\norm{e^{-A_0^\top(t-s)}v}_2^2\dd s\dd t
 =\int_0^T(T-u)\norm{e^{-A_0^\top u}v}_2^2\dd u.
\]
Bounding the final integrand by
$T\xi_0^2e^{-2\ell_0u}$ proves \eqref{op:brownian-HS}.
Finally, for an orthonormal basis $(v_j)_{j=1}^d$ of $\R^d$,
\[
 \norm{\mathcal A_T}_{\HS}^2
 =\sum_{j=1}^d\norm{\mathcal A_{T,v_j}}_{\HS}^2
 \le\chi_H^2\sum_{j=1}^d\norm{R_{T,v_j}}_{\HS}^2
 \le\frac{d\chi_H^2\xi_0^2T}{2\ell_0},
\]
which proves \eqref{op:full-HS}.
\end{proof}

\subsection{Construction and Gaussian representation of $Q$}

Having established the operator and Hilbert-Schmidt norm bounds
for $\mathcal A_T$ and its directional counterparts, we now
connect these deterministic operators to the process $Q$
introduced in Section~2. The following proposition establishes
the existence of $Q$, provides its stochastic integral
representation with respect to the fundamental martingale $M$,
and relates its second moments to the Hilbert-Schmidt norms of
$\mathcal A_{T,v}$. This connection allows us to use the preceding
operator estimates to establish concentration inequalities for
the empirical information matrix.

\begin{proposition}
\label{op:transfer}
There is a predictable centered Gaussian process $Q$, unique up to
$\PP\otimes\dd w^H$-null sets, such that
\begin{equation}\label{op:Q-energy}
 \E\int_0^T\|Q_t\|_2^2\dd w_t^H<\infty
\end{equation}
and, almost surely for all $t\in[0,T]$,
\begin{equation}\label{op:D-Q}
 \int_0^t k_H(t,s)X_s\dd s=\int_0^t Q_s\dd w_s^H.
\end{equation}
The operator $\mathcal A_T$ of \cref{op:similarity} has a
deterministic matrix kernel $\phi_H$, supported on $0<r<t<T$, and 
\begin{equation}\label{op:Q-kernel}
 Q_t=\int_0^t\phi_H(t,r)\dd M_r,\qquad
 \int_0^T\int_0^t\|\phi_H(t,r)\|_F^2
                          \dd w_r^H\dd w_t^H<\infty.
\end{equation}
holds in $L^2(\Omega;\mathbb R^d)$ for $dw^H$-almost every $t$. Furthermore, for each $v\in\R^d$,
\begin{equation}\label{op:directional-energy}
 \E\int_0^T(v^\top Q_t)^2\dd w_t^H
                   =\|\mathcal A_{T,v}\|_{\HS}^2.
\end{equation}
Moreover, with $F_t=\int_0^tX_s\dd s$,
\begin{equation}\label{op:F-control}
 (\mathcal W_{H,T}^{(d)})^{-1}Q=F
 \quad\text{almost surely in }C_0([0,T];\R^d).
\end{equation}
\end{proposition}

\begin{proof}

By Corollary~4.7, $\mathcal A_T$ is Hilbert-Schmidt.
The integral-kernel characterization of Hilbert-Schmidt
operators on $L^2$ therefore provides a deterministic
matrix-valued kernel
$\phi_H\in L^2(dw^H\otimes dw^H;\R^{d\times d})$ such that
\[
 (\mathcal A_Tg)(t)
 =\int_0^T\phi_H(t,r)g(r)\dd w_r^H,
 \qquad
 \norm{\mathcal A_T}_{\HS}^2
 =\int_0^T\int_0^T
   \norm{\phi_H(t,r)}_F^2\dd w_r^H\dd w_t^H.
\]

The operator $\mathcal A_T$ is causal, since its factors
$\mathcal W_{H,T}^{(d)}$, $\mathcal R_{A_0,T}$, and
$(\mathcal W_{H,T}^{(d)})^{-1}$ are causal. For a rational $a$, causality makes the operator from inputs
supported in $(a,T)$ to outputs in $(0,a)$ zero. Testing against
dense sets of inputs and outputs shows that its kernel vanishes on
that rectangle. The countable union over $a$ proves that
$\phi_H(t,r)=0$ for $r>t$; the diagonal is null because $\dd w^H$
has no atoms.

Let $(e_n)$ be an orthonormal basis of $\mathcal G_T^{(d)}$.
The independent standard Gaussian variables $I_M(e_n)$ define
\begin{equation}\label{op:Q-series}
 Q=\sum_{n\ge1}I_M(e_n)\mathcal A_Te_n
       \quad\text{in }L^2(\Omega;\mathcal G_T^{(d)}).
\end{equation}
Convergence follows from
$\sum_n\|\mathcal A_Te_n\|_{\mathcal G_T^{(d)}}^2
=\|\mathcal A_T\|_{\HS}^2<\infty$.
The isometry identifies this series with \eqref{op:Q-kernel}.
To obtain a predictable version, approximate $\phi_H$ by simple
kernels on rectangles whose input interval lies strictly before
the output interval. Such kernels are dense in the triangular
$L^2$ space, and their stochastic integrals are predictable step
processes. The predictable subspace is closed in
$L^2(\PP\otimes\dd w^H)$, giving predictability of the limit.
This proves \eqref{op:Q-energy} and \eqref{op:Q-kernel}.

To identify the derivative, integrate \eqref{eq:model}. The
continuous process $F$ solves
$F'_t+A_0F_t=W_t^H$, $F_0=0$, and hence
\begin{equation}\label{op:integrated-process}
 F=\mathcal R_{A_0,T}W^H.
\end{equation}
Write $\Phi_Hh(t)=\int_0^t k_H(t,s)h'(s)\dd s$ for $C^1$ paths
vanishing at zero. The map
$w\mapsto\Phi_H\mathcal R_{A_0,T}w$ is bounded from
$C_0([0,T];\R^d)$ into itself: its derivative input is
$w-A_0\mathcal R_{A_0,T}w$, and
\[
 \int_0^t|k_H(t,s)|\dd s
 =\kappa_H^{-1}B(3/2-H,3/2-H)t^{2-2H}.
\]
Continuity follows after the substitution $s=tu$ by dominated
convergence. It follows that $D=\Phi_HF$ is a continuous Gaussian
process in the closed Gaussian span of $M$.

For $g\in\mathcal G_T^{(d)}$, set
$h_g=(\mathcal W_{H,T}^{(d)})^{-1}g$.
Using \eqref{op:control-map} and bounded linearity gives
\[
 \E[D_t I_M(g)]
   =(\Phi_H\mathcal R_{A_0,T}h_g)(t).
\]
The path $\mathcal R_{A_0,T}h_g$ is $C^1$ and belongs to the
Cameron-Martin space by \cref{op:similarity}.
Therefore \eqref{op:control-transform} identifies this covariance as
$\int_0^t(\mathcal A_Tg)(s)\dd w_s^H$.
The series \eqref{op:Q-series} gives the same covariance for
$\int_0^tQ_s\dd w_s^H$. Both variables lie in the closed Gaussian
span of $M$, so equality of all such covariances proves equality
in $L^2(\Omega)$ for each $t$.
The integral of $Q$ is pathwise continuous by Cauchy-Schwarz and
$w_T^H<\infty$. Equality at rational times extends by continuity
to \eqref{op:D-Q} for every $t$ on one probability-one event.
Uniqueness is the uniqueness of the density of an absolutely
continuous function.

For completeness, $(\mathcal W_{H,T}^{(d)})^{-1}$ maps
$\mathcal G_T^{(d)}$ continuously into $C_0([0,T];\R^d)$.
The series therefore also defines
$(\mathcal W_{H,T}^{(d)})^{-1}Q$ as a continuous Gaussian path.
Its covariance with $I_M(g)$ at time $t$ is
\[
 \bigl((\mathcal W_{H,T}^{(d)})^{-1}\mathcal A_Tg\bigr)(t)
       =(\mathcal R_{A_0,T}h_g)(t)
       =\E[F_tI_M(g)].
\]
The same Gaussian-span and continuity argument proves
\eqref{op:F-control}. Finally, projection onto $v$ in
\eqref{op:Q-series} and the isometry yield
\eqref{op:directional-energy}.
\end{proof}


\section{Concentration inequalities and Fisher information bounds}
\label{sec:concentration}\label{sec:concentration-information}

For a unit vector $v\in\R^d$, define the process
$Y_t^v=v^\top Q_t$. By the Gaussian representation of $Q$
established in Proposition~\ref{op:transfer}, we have
\[
 Y^v=\sum_{n=1}^\infty I_M(e_n)\mathcal A_{T,v}e_n,
\]
where $(e_n)_{n\ge1}$ is an orthonormal basis of
$\mathcal G_T^{(d)}$ and
$\mathcal A_{T,v}=\pi_v\mathcal A_T$.
The series converges in $L^2(\Omega;\mathcal G_T)$ since
$\mathcal A_{T,v}$ is Hilbert-Schmidt. Thus $Y^v$ is a
centred Gaussian random element of $\mathcal G_T$ with
covariance operator $\mathcal A_{T,v}\mathcal A_{T,v}^*$. Introduce the operator
\begin{equation}\label{conc:covariance-operator}
 \mathcal K_{T,v}
   =\frac1T\mathcal A_{T,v}^*\mathcal A_{T,v}
       \quad\text{on }\mathcal G_T^{(d)}.
\end{equation}
Its nonzero eigenvalues equal those of
$T^{-1}\mathcal A_{T,v}\mathcal A_{T,v}^*$, the covariance operator
of $T^{-1/2}Y^v$.
In particular,
\begin{equation}\label{conc:p-rho}
 \begin{split}
 p_{T,v}&=\tr\mathcal K_{T,v}
   =T^{-1}\|\mathcal A_{T,v}\|_{\HS}^2=v^\top C_T^\circ v,\\
 \rho_{T,v}&=\|\mathcal K_{T,v}\|_{\op}
   =T^{-1}\|\mathcal A_{T,v}\|_{\op}^2.
 \end{split}
\end{equation}
\Cref{op:bounds} immediately yields
\begin{equation}\label{conc:rho-bound}
 \rho_{T,v}\le\frac{\Gamma_H}{T},\qquad
 p_{T,v}\le\overline\kappa.
\end{equation}
Thus the largest normalized squared singular value is bounded
by a constant times $T^{-1}$, while their sum is bounded.

\begin{lemma}
\label{conc:quadratic-lemma}
Let $(\mu_j)_{j\ge1}$ be nonnegative,
$p=\sum_j\mu_j<\infty$, and $\rho=\sup_j\mu_j$.
For independent standard normal variables $(\zeta_j)$, the series
$Z=\sum_j\mu_j(\zeta_j^2-1)$ converges in $L^2$.
If $p>0$, then, for every $x>0$,
\begin{equation}\label{conc:quadratic-tail}
 \PP(|Z|\ge x)
 \le2\exp\left\{-\frac{x^2}{4\rho(p+x)}\right\}.
\end{equation}
If $p=0$, then $Z=0$ almost surely.
\end{lemma}

\begin{proof}
The case $p=0$ is immediate, so assume $p>0$.
The variance of the series is $2\sum_j\mu_j^2\le2\rho p<\infty$.
For $0\le t<(2\rho)^{-1}$, the scalar Gaussian moment formula and
$-\log(1-u)-u\le u^2/[2(1-u)]$ give
\begin{equation}\label{conc:upper-mgf}
 \log\E e^{tZ}
 =\frac12\sum_j\{-\log(1-2t\mu_j)-2t\mu_j\}
 \le\frac{t^2\rho p}{1-2t\rho}.
\end{equation}
One first applies this calculation to finite sums. For a fixed
$t<(2\rho)^{-1}$, the bound at a slightly larger argument gives
uniform integrability of the exponentials, which justifies
passage to the limit.
The exponential Markov inequality with
$t=x/[2\rho(p+x)]$ yields
\[
 \PP(Z\ge x)
 \le\exp\{-x^2/[4\rho(p+x)]\}.
\]
For the lower tail, $u-\log(1+u)\le u^2/2$ implies
$\log\E e^{-tZ}\le t^2\rho p$ for $t\ge0$.
The choice $t=x/(2\rho p)$ gives
$\PP(Z\le-x)\le\exp\{-x^2/(4\rho p)\}$.
Adding the two estimates proves the claim.
\end{proof}

\begin{proof}[Proof of \cref{thm:concentration}]
Diagonalizing the covariance of $T^{-1/2}Y^v$ gives
\[
 v^\top(C_T-C_T^\circ)v
   \stackrel{\mathrm{law}}=
       \sum_{j\ge1}\mu_j(\zeta_j^2-1),
\]
where $(\mu_j)$ are the nonzero eigenvalues of
$\mathcal K_{T,v}$.
Apply \cref{conc:quadratic-lemma} with \eqref{conc:p-rho}
and \eqref{conc:rho-bound}.
The bound retaining $p_{T,v}$ proves
\eqref{stat:concentration-exact} and substituting
$p_{T,v}\le\overline\kappa$ proves
\eqref{stat:concentration-uniform}.
\end{proof}

We now turn to the deterministic bounds on the normalized
Fisher information matrix $C_T^\circ$. The following proposition
shows that $C_T^\circ$ can be bounded above and below by the
corresponding information matrix in the Brownian setting
($H=1/2$), with comparison constants depending only on $H$.

\begin{proposition}
\label{info:comparison}
For $T>0$, let
\begin{equation}\label{info:Brownian-matrix}
 B_T=\frac1T\int_0^T(T-u)e^{-A_0u}e^{-A_0^\top u}\dd u.
\end{equation}
Then
\begin{equation}\label{info:Loewner-comparison}
 \sin^2(\pi H)B_T\preceq C_T^\circ
          \preceq\sin^{-2}(\pi H)B_T .
\end{equation}
\end{proposition}

\begin{proof}
For each unit vector $v$, the two-sided Hilbert-Schmidt
comparison in \cref{op:bounds} gives
\[
 \frac{\sin^2(\pi H)}T\|R_{T,v}\|_{\HS}^2
 \le v^\top C_T^\circ v
 \le\frac{1}{T\sin^2(\pi H)}\|R_{T,v}\|_{\HS}^2.
\]
By \eqref{op:brownian-HS},
$T^{-1}\|R_{T,v}\|_{\HS}^2=v^\top B_Tv$.
The inequalities for all directions are precisely
\eqref{info:Loewner-comparison}.
\end{proof}

\begin{proof}[Proof of \cref{thm:information}]
The upper bound follows for all $T>0$ from
\[
 v^\top B_Tv
 \le\int_0^\infty\xi_0^2e^{-2\ell_0u}\dd u
 =\frac{\xi_0^2}{2\ell_0}.
\]
For the lower bound, use
\[
 1=\|v\|_2
   =\|e^{A_0^\top u}e^{-A_0^\top u}v\|_2
   \le e^{a_0u}\|e^{-A_0^\top u}v\|_2 .
\]
For $T\ge2$ and $0\le u\le1$, $(T-u)/T\ge1/2$, and consequently
\[
 v^\top B_Tv
 \ge\frac12\int_0^1 e^{-2a_0u}\dd u
 =\frac{1-e^{-2a_0}}{4a_0}.
\]
Multiplying the lower and upper bounds by the appropriate
factors in \eqref{info:Loewner-comparison} gives
\eqref{stat:information-bounds}.
\end{proof}

More generally, integrating over $[0,b]$ for $0<b<T$ gives
\begin{equation}\label{info:window}
 C_T^\circ\succeq
 \sin^2(\pi H)\left(1-\frac bT\right)
       \frac{1-e^{-2a_0b}}{2a_0}I_d.
\end{equation}
The length-one window provides a convenient explicit constant and
the full matrix comparison can be used when sharper drift-specific
information is available.

\begin{remark}
The linear dependence on $T$ in the concentration inequality
of Theorem~\ref{thm:concentration} is optimal within the stated
class of inequalities, already in dimension one. Indeed, fix $H\in(0,1)$ and consider a scalar drift
$A_0=\theta>0$. Write
\[
 S=N_{\alpha,T}R_{\theta,T}V_{\alpha,T}.
\]
The Gaussian quadratic-form representation and unitary
invariance give
\[
 \operatorname{Var}(C_T)
 =
 \frac{2}{T^2}\norm{S}_{S_4}^4,
\]
where $\norm{\cdot}_{S_4}$ denotes the Schatten norm of order
four, satisfying
$\norm{B}_{S_4}^4=\norm{BB^*}_{\HS}^2$.
Using the inverse relation
$R_{\theta,T}=V_{\alpha,T}SN_{\alpha,T}$,
\eqref{op:factor-bounds} yields
\[
 \norm{S}_{S_4}^4
 \ge \sin^4(\pi H)\norm{R_{\theta,T}}_{S_4}^4.
\]
The integral kernel of $R_{\theta,T}R_{\theta,T}^*$ is
\[
 R_B(s,t)
 =
 \int_0^{s\wedge t}
 e^{-\theta(s-r)}e^{-\theta(t-r)}\dd r
 =
 \frac{e^{-\theta|t-s|}-e^{-\theta(t+s)}}{2\theta}.
\]
For $1\le s\le T-1$ and $s\le t\le s+1$, we have
\[
 R_B(s,t)\ge
 b_\theta:=
 \frac{e^{-\theta}(1-e^{-2\theta})}{2\theta}>0.
\]
Integrating over this strip and its reflection gives
\[
 \norm{R_{\theta,T}}_{S_4}^4
 =
 \int_0^T\int_0^T R_B(s,t)^2\dd s\dd t
 \ge 2(T-2)b_\theta^2.
\]
Consequently, for every $T\ge4$,
\[
 \operatorname{Var}(C_T)
 \ge
 \frac{4\sin^4(\pi H)b_\theta^2(T-2)}{T^2}
 \ge
 \frac{2\sin^4(\pi H)b_\theta^2}{T}.
\]

Suppose now that, for some constant $G>0$ independent of $T$
and some positive function $N(T)$, the concentration inequality
\[
 \PP\bigl(\abs{C_T-\E C_T}\ge x\bigr)
 \le
 2\exp\left\{
 -\frac{N(T)x^2}{4G(\E C_T+x)}
 \right\}
\]
holds for every $T\ge4$ and $x>0$.
Since $\E C_T\le\overline\kappa$, integration of the tail
probability yields
\[
 \begin{aligned}
 \operatorname{Var}(C_T)
 &=
 2\int_0^\infty x\,
 \PP\bigl(\abs{C_T-\E C_T}\ge x\bigr)\dd x\\
 &\le
 4\int_0^\infty
 x e^{-N(T)x^2/(8G\overline\kappa)}\dd x
 +
 4\int_0^\infty
 x e^{-N(T)x/(8G)}\dd x\\
 &=
 \frac{16G\overline\kappa}{N(T)}
 +
 \frac{256G^2}{N(T)^2},
 \end{aligned}
\]
where we split the integral at $x=\overline\kappa$ and
extend each resulting integral to the positive half-line.

Combining the upper and lower variance bounds necessarily
gives $N(T)=O(T)$ as $T\to\infty$. Thus, for every fixed
$H\in(0,1)$, the linear order of the concentration exponent
is optimal within this class of inequalities.
\end{remark}

\section{Restricted eigenvalues and estimation}
\label{sec:lasso-proofs}

Throughout this section \(T\ge2\), and
\(\Gamma_H,\overline\kappa,\underline\kappa\) have the meaning fixed in
Section~\ref{sec:main-results}. We first pass from concentration in a
fixed direction to a restricted-eigenvalue bound, then control the
martingale and apply the optimality conditions of the penalised
likelihood.

\subsection{Sparse quadratic forms and matrix cones}

\begin{lemma}
\label{lemma:net-bound}
For \(m\in\{1,\ldots,d\}\) and \(x>0\),
\begin{equation}\label{stat:net-bound}
 \PP\!\left(\Delta_m(C_T-C_T^\circ)\ge3x\right)
 \le2\exp\!\left\{
       m\log\frac{21ed}{m}
       -\frac{Tx^2}{4\Gamma_H(\overline\kappa+x)}
       \right\}.
\end{equation}
\end{lemma}

\begin{proof}
For each $J\subseteq[d]$ with $|J|=m$, choose a maximal
$1/10$-separated subset $\mathcal N_J$ of the unit sphere
of $\mathbb R^J$. Maximality makes $\mathcal N_J$ a
$1/10$-net, while the balls of radius $1/20$ centred at its
points are disjoint up to their boundaries and lie
inside the ball of radius \(21/20\), giving
\(|\mathcal N_J|\le21^m\).

For a symmetric matrix \(D\), write
\[
 M_J=\|D_{JJ}\|_{\op}
 =\sup_{\substack{\|u\|_2=1\\\supp(u)\subseteq J}}|u^\top Du|.
\]
Given such a vector \(u\), take \(w\in\mathcal N_J\) with
\(\|u-w\|_2\le1/10\). Since \(u,w\) and \(u-w\) are supported on
\(J\),
\[
 |u^\top Du-w^\top Dw|
 \le |(u-w)^\top Du|+|w^\top D(u-w)|
 \le\frac15 M_J.
\]
It follows that
\[
 M_J\le\frac54\max_{w\in\mathcal N_J}|w^\top Dw|
 \le3\max_{w\in\mathcal N_J}|w^\top Dw|.
\]
Every vector with at most \(m\) nonzero coordinates is supported in
some \(J\) of size \(m\), and
\(\binom dm\le(ed/m)^m\). Applying
\eqref{stat:concentration-uniform} to the net points and summing over
the supports we obtain \eqref{stat:net-bound}.
\end{proof}

\begin{lemma}
\label{stat:cone-reduction}
For a symmetric \(D\in\R^{d\times d}\),
\(s\in\{1,\ldots,d^2\}\), and \(c_0>0\),
\begin{equation}\label{stat:cone-reduction-bound}
 \sup_{B\in\mathcal C(s,c_0)\setminus\{0\}}
 \frac{|\tr(BDB^\top)|}{\|B\|_F^2}
 \le(2+c_0)^2\Delta_{m_s}(D).
\end{equation}
\end{lemma}

\begin{proof}
Put \(\delta_D=\Delta_{m_s}(D)\). If a matrix \(V\) has at most
\(3s\) nonzero entries, each row has at most
\(m_s=\min\{3s,d\}\) nonzero coordinates. Applying
\eqref{stat:sparse-deviation} row by row gives
\begin{equation}\label{stat:sparse-quadratic}
 |\tr(VDV^\top)|\le\delta_D\|V\|_F^2.
\end{equation}
If \(U\) has at most \(2s\) nonzero entries and \(V\) has at most
\(s\), then \(\rho U+\rho^{-1}V\) and
\(\rho U-\rho^{-1}V\) each have at most \(3s\), for every
\(\rho>0\). Consequently, 
\[
 |\tr(UDV^\top)|
 \le\frac{\delta_D}{2}
       \left(\rho^2\|U\|_F^2+\rho^{-2}\|V\|_F^2\right).
\]
Minimising over \(\rho\), with the zero-norm cases immediate, proves
\begin{equation}\label{stat:sparse-bilinear}
 |\tr(UDV^\top)|\le\delta_D\|U\|_F\|V\|_F.
\end{equation}

Now fix \(B\in\mathcal C(s,c_0)\) and a set \(S\) satisfying
\eqref{stat:cone}. Arrange the entries indexed by \(S^c\) in
decreasing order of magnitude and partition them into blocks
\(S_1,S_2,\ldots\), each of size \(s\) except possibly the last.
If \(S^c\) is empty, put \(S_1=\varnothing\). Let \(S_0=S\cup S_1\).
Whenever \(S_{j+1}\) is nonempty, \(S_j\) has size \(s\), and
\[
 \|B_{S_{j+1}}\|_F
 \le\sqrt{s}\max_{k\in S_{j+1}}|B_k|
 \le s^{-1/2}\|B_{S_j}\|_1.
\]
Here \(k\) denotes a matrix-entry index. Consequently,
\[
 \sum_{j\ge2}\|B_{S_j}\|_F
 \le s^{-1/2}\|B_{S^c}\|_1
 \le c_0s^{-1/2}\|B_S\|_1
 \le c_0\|B\|_F.
\]
The sum is finite and is zero when there is no second block.
Expand \(B=B_{S_0}+\sum_{j\ge2}B_{S_j}\). The first block has at
most \(2s\) nonzero entries, and each subsequent block has at most
\(s\). Applying \eqref{stat:sparse-quadratic} to the diagonal terms
and \eqref{stat:sparse-bilinear} to the cross terms gives
\begin{align*}
 |\tr(BDB^\top)|
 &\le\delta_D
   \left(\|B_{S_0}\|_F+\sum_{j\ge2}\|B_{S_j}\|_F\right)^2\\
 &\le\delta_D(1+c_0)^2\|B\|_F^2
 \le\delta_D(2+c_0)^2\|B\|_F^2.
\end{align*}
\end{proof}

\begin{proof}[Proof of Proposition~\ref{stat:RE}]
Write \(a=a_{s,c_0}\). Lemma~\ref{lemma:net-bound}, applied with
\(m=m_s\) and \(x=a/3\), gives
\[
 \PP(\mathcal D_{s,c_0}^c)
 \le2\exp\!\left\{
 m_s\log\frac{21ed}{m_s}
 -\frac{Ta^2}{36\Gamma_H(\overline\kappa+a/3)}
 \right\}.
\]
The denominator in the last term is at most
\(36\Gamma_H(\overline\kappa+a)\); hence
\eqref{stat:RE-horizon} makes this probability at most \(\delta/2\).
For every \(B\in\mathcal C(s,c_0)\), on \(\mathcal D_{s,c_0}\),
\begin{align*}
 \|BQ\|_{L_T^2}^2
 &=\tr(BC_TB^\top)\\
 &\ge\tr(BC_T^\circ B^\top)
       -|\tr(B(C_T-C_T^\circ)B^\top)|\\
 &\ge\left\{\underline\kappa-(2+c_0)^2a\right\}\|B\|_F^2
 =\frac{\underline\kappa}{2}\|B\|_F^2.
\end{align*}
The second inequality uses Theorem~\ref{thm:information} and
Lemma~\ref{stat:cone-reduction}.
\end{proof}

\subsection{The martingale control}

\begin{proof}[Proof of Proposition~\ref{stat:score}]
Let \(L=\overline\kappa+a_{s,c_0}\). On \(\mathcal D_{s,c_0}\),
the coordinate directions give
\[
 (C_T)_{jj}\le(C_T^\circ)_{jj}+a_{s,c_0}\le L.
\]
Positive semidefiniteness then implies
\(|(C_T)_{ij}|^2\le(C_T)_{ii}(C_T)_{jj}\le L^2\).
When \(m_s=d\), the event also gives
\(\|C_T-C_T^\circ\|_{\op}\le a_{s,c_0}\), and therefore
\(\lambda_{\max}(C_T)\le L\).

For \(i,j\in[d]\), consider
\[
 N_t^{ij}=\frac1T\int_0^t Q_u^j\,\dd M_u^i,
 \qquad 0\le t\le T.
\]
Proposition~\ref{op:transfer} ensures that this is a continuous
square-integrable martingale. Its terminal value and bracket satisfy
\[
 N_T^{ij}=(\varepsilon_T)_{ij},\qquad
 \langle N^{ij}\rangle_T
 =\frac1{T^2}\int_0^T(Q_u^j)^2\,\dd w_u^H
 =\frac{(C_T)_{jj}}T.
\]
In particular, the bracket is at most \(L/T\) on
\(\mathcal D_{s,c_0}\).

If \(N\) is a continuous local martingale starting at zero, then
\(\exp\{\theta N_t-\theta^2\langle N\rangle_t/2\}\) is a
nonnegative supermartingale. For \(u,v>0\), Markov's inequality
with \(\theta=u/v\) gives
\[
 \PP(N_T\ge u,\ \langle N\rangle_T\le v)
 \le\exp\!\left\{-\frac{u^2}{2v}\right\}.
\]
Applying the same bound to \(-N\) yields
\[
 \PP(|N_T|\ge u,\ \langle N\rangle_T\le v)
 \le2\exp\!\left\{-\frac{u^2}{2v}\right\}.
\]
It follows that
\begin{align*}
 \PP\!\left(|(\varepsilon_T)_{ij}|>\lambda/2,\
                     \mathcal D_{s,c_0}\right)
 &\le2\exp\!\left\{-\frac{T\lambda^2}{8L}\right\}\\
 &\le2\left(\frac{\delta}{4d^2}\right)^2,
\end{align*}
where the final step uses \eqref{stat:penalty}. Summing over
the \(d^2\) entries bounds the failure probability on
\(\mathcal D_{s,c_0}\) by \(\delta^2/(8d^2)\le\delta/2\).
Combining this with Proposition~\ref{stat:RE} proves
\eqref{stat:joint-event}. 
\end{proof}

\subsection{The basic inequality and the oracle bound}

\begin{lemma}\label{stat:basic}
On \(\{\|\varepsilon_T\|_{\max}\le\lambda/2\}\), the following
inequality holds for every \(A\in\R^{d\times d}\). With
\(S=\supp(A)\) and \(\Delta=\widehat A_\lambda-A\),
\begin{equation}\label{stat:basic-bound}
 \|(\widehat A_\lambda-A_0)Q\|_{L_T^2}^2
 +\|\Delta Q\|_{L_T^2}^2+\lambda\|\Delta_{S^c}\|_1
 \le\|(A-A_0)Q\|_{L_T^2}^2+3\lambda\|\Delta_S\|_1.
\end{equation}
\end{lemma}

\begin{proof}
The gradient of the contrast is
\(\nabla L_T(A)=\varepsilon_T+(A-A_0)C_T\).
The optimality conditions provide
\(U\in\partial\|\widehat A_\lambda\|_1\) such that
\begin{equation}\label{stat:KKT}
 \varepsilon_T+(\widehat A_\lambda-A_0)C_T+\lambda U=0.
\end{equation}
Thus \(|U_{ij}|\le1\), with
\(U_{ij}=\operatorname{sign}((\widehat A_\lambda)_{ij})\)
on the support of \(\widehat A_\lambda\) and
\begin{align*}
 &\|(\widehat A_\lambda-A_0)Q\|_{L_T^2}^2
   -\|(A-A_0)Q\|_{L_T^2}^2+\|\Delta Q\|_{L_T^2}^2\\
 &\qquad
 =2\langle(\widehat A_\lambda-A_0)C_T,\Delta\rangle_F\\
 &\qquad
 =-2\langle\varepsilon_T,\Delta\rangle_F
       +2\lambda\langle U,A-\widehat A_\lambda\rangle_F.
\end{align*}
On \(\{\|\varepsilon_T\|_{\max}\le\lambda/2\}\), the first term is at most
\(\lambda\|\Delta\|_1\). The subgradient inequality bounds the
second term by
\(2\lambda(\|A\|_1-\|\widehat A_\lambda\|_1)\).
Since \(A_{S^c}=0\),
\[
 \|A\|_1-\|\widehat A_\lambda\|_1
 \le\|\Delta_S\|_1-\|\Delta_{S^c}\|_1.
\]
Combining these estimates proves \eqref{stat:basic-bound}.
\end{proof}

\begin{proof}[Proof of Theorem~\ref{stat:oracle}]
Work on the event in \eqref{stat:joint-event} for
\((s,c_0)=(s_0,3+3/\nu)\). Fix a comparison matrix \(A\) with
\(\|A\|_0\le s_0\), and write
\[
 S=\supp(A),\qquad \Delta=\widehat A_\lambda-A,\qquad
 R_A=\|(A-A_0)Q\|_{L_T^2}^2.
\]
If \(3\lambda\|\Delta_S\|_1\le\nu R_A\), then
\eqref{stat:basic-bound} immediately yields
\[
 \|(\widehat A_\lambda-A_0)Q\|_{L_T^2}^2\le(1+\nu)R_A.
\]
Otherwise \(R_A<3\lambda\|\Delta_S\|_1/\nu\), and the same
basic inequality implies
\[
 \lambda\|\Delta_{S^c}\|_1
 \le R_A+3\lambda\|\Delta_S\|_1
 <(3+3/\nu)\lambda\|\Delta_S\|_1.
\]
Hence \(\Delta\in\mathcal C(s_0,3+3/\nu)\). The restricted
eigenvalue bound gives
\[
 \|\Delta_S\|_1
 \le\sqrt{|S|}\,\|\Delta\|_F
 \le\sqrt{\frac{2|S|}{\underline\kappa}}\,
                      \|\Delta Q\|_{L_T^2}.
\]
Using \(ab\le a^2+b^2/4\), we obtain
\[
 3\lambda\|\Delta_S\|_1
 \le\|\Delta Q\|_{L_T^2}^2
       +\frac{9\lambda^2}{2\underline\kappa}|S|.
\]
Substitution in \eqref{stat:basic-bound} cancels the prediction
norm of \(\Delta\) and shows that
\[
 \|(\widehat A_\lambda-A_0)Q\|_{L_T^2}^2
 \le R_A+\frac{9\lambda^2}{2\underline\kappa}|S|.
\]
Both cases imply the oracle inequality for this \(A\).
The event on which the argument holds is independent of \(A\) and
taking the infimum over all comparison matrices proves
\eqref{stat:oracle-bound}.
\end{proof}

\subsection{Exact sparsity and the selected support}

\begin{proof}[Proof of Corollary~\ref{stat:exact}]
On the event in \eqref{stat:joint-event} for \((s,c_0)=(s_0,6)\),
apply Lemma~\ref{stat:basic} with \(A=A_0\). With
\(\Delta=\widehat A_\lambda-A_0\) and \(S=\supp(A_0)\), this gives
\begin{equation}\label{stat:exact-basic}
 2\|\Delta Q\|_{L_T^2}^2+\lambda\|\Delta_{S^c}\|_1
 \le3\lambda\|\Delta_S\|_1.
\end{equation}
In particular,
\(\Delta\in\mathcal C(s_0,3)\subseteq\mathcal C(s_0,6)\).
Using the restricted eigenvalue bound,
\[
 \underline\kappa\|\Delta\|_F^2
 \le2\|\Delta Q\|_{L_T^2}^2
 \le3\lambda\sqrt{s_0}\|\Delta\|_F.
\]
If \(\Delta\ne0\), division gives
\(\|\Delta\|_F\le3\lambda\sqrt{s_0}/\underline\kappa\);
the same bound is immediate when \(\Delta=0\).
Squaring proves \eqref{stat:Frobenius}. Substitution into
\eqref{stat:exact-basic} proves \eqref{stat:prediction}, while
\[
 \|\Delta\|_1
 \le4\|\Delta_S\|_1
 \le4\sqrt{s_0}\|\Delta\|_F
 \le\frac{12s_0\lambda}{\underline\kappa}
\]
proves \eqref{stat:l1}. Finally,
\(a_{s_0,6}=\underline\kappa/128\); inserting the equality choice
in \eqref{stat:penalty} into \eqref{stat:Frobenius} gives
\eqref{stat:explicit-error}.
\end{proof}

\begin{proof}[Proof of Corollary~\ref{stat:support}]
Stability implies that \(A_0\) is invertible, and hence
\[
 d=\rank(A_0)\le\|A_0\|_0\le s_0.
\]
Thus \(m_{s_0}=d\), and Proposition~\ref{stat:score} gives
\(\lambda_{\max}(C_T)\le\overline\kappa+a_{s_0,6}\) on the
event under consideration.

Let \(\widehat S=\supp(\widehat A_\lambda)\) and
\(\Delta=\widehat A_\lambda-A_0\). For each
\((i,j)\in\widehat S\), the subgradient in \eqref{stat:KKT}
satisfies \(|U_{ij}|=1\). Therefore
\[
 |(\Delta C_T)_{ij}|
 =|\lambda U_{ij}+(\varepsilon_T)_{ij}|
 \ge\lambda/2.
\]
Squaring and summing over \(\widehat S\), and then using
\(C_T^2\preceq\lambda_{\max}(C_T)C_T\), yields
\begin{align*}
 \frac{\lambda^2}{4}|\widehat S|
 &\le\|\Delta C_T\|_F^2
 =\tr(\Delta C_T^2\Delta^\top)\\
 &\le\lambda_{\max}(C_T)\|\Delta Q\|_{L_T^2}^2\\
 &\le(\overline\kappa+a_{s_0,6})
       \frac{9s_0\lambda^2}{2\underline\kappa}.
\end{align*}
Division by \(\lambda^2/4\), together with
\(|\widehat S|\le d^2\), proves \eqref{stat:support-bound}.
\end{proof}

\section{Simulation study}\label{sec:simulation}

This section illustrates the results of \cref{sec:main-results} on simulated data. We
compare the Lasso estimator and the maximum likelihood estimator (MLE) as
the dimension $d$ grows and, for a given drift matrix, examine how the Hurst
index $H$ affects the estimation error as the horizon $T$ grows. The design
follows that of \citet[Section~5]{Ciolek2020},
who considered the Brownian case $H=1/2$.

The Lasso estimator $\widehat A_\lambda$ in \eqref{eq:lasso} and the MLE
$\widehat A_{\mathrm{MLE}}=-\widehat S_TC_T^{-1}$ are computed from the
statistics $C_T$ and $\widehat S_T$ in \eqref{eq:information-score} on paths simulated with time
increments of $0.0025$, with the likelihood transform of \cref{sec:model}
evaluated by the fast Fourier transform. The bounds of \cref{sec:main-results} are stated
for penalties satisfying \eqref{stat:penalty}, whose right-hand side depends on the true
drift matrix $A_0$ through the constants in \eqref{stat:constants}. Since $A_0$ is unknown,
we select the penalty from the observed path. For each horizon $T$, the
Lasso estimator is computed on $[0,T]$ over a grid of penalties below
$\|\widehat S_T\|_{\max}$, which is the smallest penalty for which
$\widehat A_\lambda=0$, and we take the penalty minimising
Akaike's criterion $-\ell_T(\widehat A_\lambda)+\|\widehat A_\lambda\|_0$,
with $\ell_T$ the log likelihood \eqref{eq:loglikelihood}. The true drift matrix $A_0$ has
$s_0=0.2\,d^2$ nonzero entries. For each dimension, it is generated once and held fixed for every
$H$, every horizon $T$, and every path, so that for a given $d$ only the
noise varies. For each $d\in\{5,10,\dots,30\}$ and
$H\in\{0.1,0.2,\dots,0.9\}$, we simulate $100$ independent paths up to
$T=2400$. Numerical details are given in \cref{app:sim}.

\subsection{Dimension}\label{sec:sim-dim}

\begin{figure}[!htb]
\centering
\includegraphics[width=0.92\textwidth]{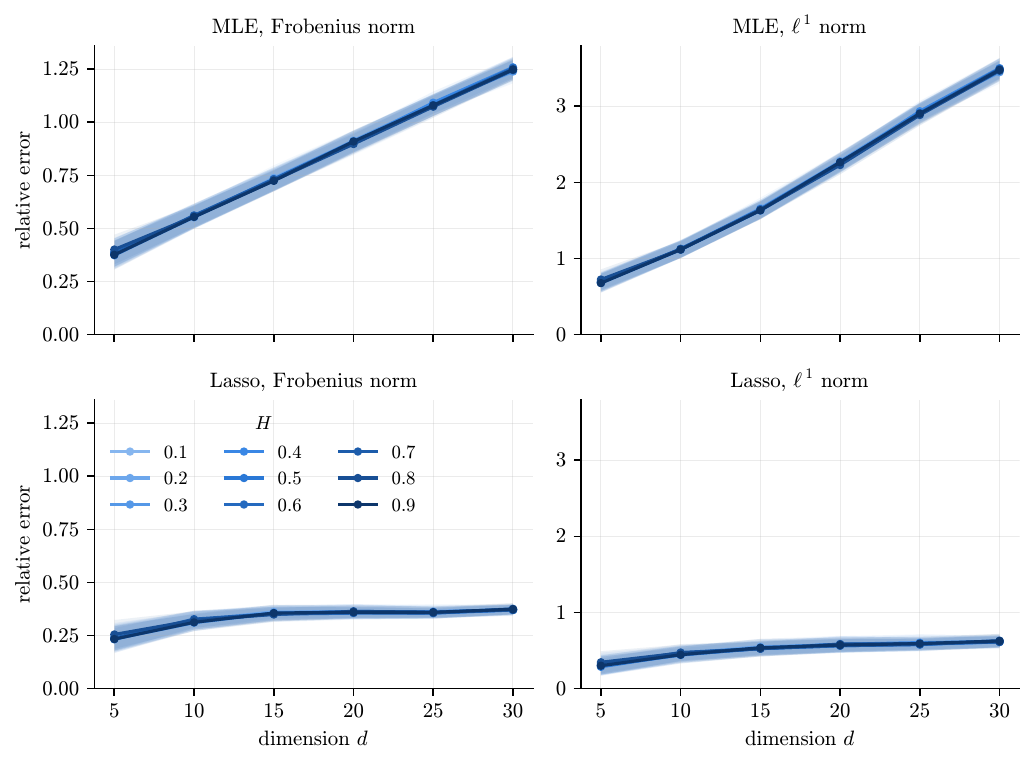}
\caption{Relative errors of the MLE (top) and the Lasso estimator (bottom)
against $d$, for $T=40$ and $s_0=0.2\,d^2$:
$\|\widehat A-A_0\|_F/\|A_0\|_F$ (left) and $\|\widehat A-A_0\|_1/\|A_0\|_1$
(right).
Lines show the mean and bands one
standard deviation over $100$ independent paths, with one curve for each
$H\in\{0.1,0.2,\dots,0.9\}$. The curves overlap.}
\label{fig:sim-main}
\end{figure}

We take $T=40$ and, as in \citet[Section~5]{Ciolek2020}, report the errors of
both estimators relative to the norm of $A_0$,
$\|\widehat A-A_0\|_F/\|A_0\|_F$ and $\|\widehat A-A_0\|_1/\|A_0\|_1$
(\cref{fig:sim-main}). We observe that the relative error of the MLE
grows with $d$ in both norms and exceeds one at the largest dimensions,
whereas that of the Lasso estimator is smaller at every dimension and stays
below one. In the Frobenius norm and averaged over $H$, the relative error
of the MLE increases from $0.38$ at $d=5$ to $1.25$ at
$d=30$, so that for $d\ge25$ the error of the MLE is
larger than $\|A_0\|_F$ itself, while that of the Lasso estimator lies
between $0.24$ and $0.37$. The larger error of the MLE is the cost of
estimating all $d^2$ entries. Indeed,
$\widehat A_{\mathrm{MLE}}-A_0=-\varepsilon_TC_T^{-1}$ by \eqref{eq:information-score}, where
$(\varepsilon_T)_{ij}$ has variance $(C_T^\circ)_{jj}/T$. By \cref{thm:concentration,thm:information}, every entry of the MLE therefore carries an error of order
$T^{-1/2}$, whether or not the corresponding entry of $A_0$ vanishes.

Recall from \cref{stat:exact-horizon-remark} that, with the penalty at equality in \eqref{stat:penalty}, the
bound \eqref{stat:explicit-error} on the squared Frobenius error
$\|\widehat A_\lambda-A_0\|_F^2$ has order $s_0\log(d^2/\delta)/T$; with the
same penalty, the bound \eqref{stat:l1} on the $\ell^1$ error
$\|\widehat A_\lambda-A_0\|_1$ has order $s_0\sqrt{\log(d^2/\delta)/T}$. For
our drift matrices, the constants in \eqref{stat:constants} can be taken independent of $d$
(\cref{app:sim-drift}). In agreement with these bounds, the
errors grow no faster in $d$ than these orders: the mean of
$T\,\|\widehat A_\lambda-A_0\|_F^2/(s_0\log(d^2))$ decreases from
$3.01$ at $d=5$ to $0.58$ at $d=30$, and the
mean of $\sqrt{T}\,\|\widehat A_\lambda-A_0\|_1/(s_0\sqrt{\log(d^2)})$
decreases from $2.18$ to $0.80$.

\begin{figure}[!htb]
\centering
\includegraphics[width=0.92\textwidth]{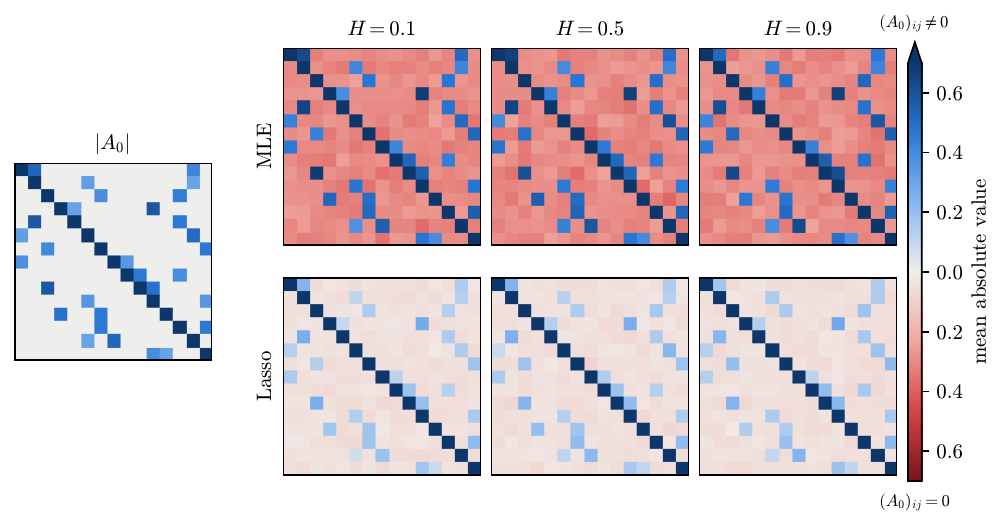}
\caption{Absolute values of the entries of the drift matrix $A_0$ with
$d=15$ and $s_0=45$ (left), and the mean absolute value of each
entry of the MLE (top) and the Lasso estimator (bottom) over the
$100$ independent paths at $T=40$, for $H=0.1$, $0.5$, and $0.9$
(columns). Entries where $A_0$ is nonzero are shown in blue and entries
where $A_0$ is zero in red, so that the shade of red is the mean absolute
error on these entries. The colour scale is clipped at $1.2$ times the
largest absolute off-diagonal entry of $A_0$; the diagonal entries of $A_0$
equal $2$.}
\label{fig:sim-heat}
\end{figure}

\Cref{fig:sim-heat} compares the true drift matrix for $d=15$ with the
mean absolute values of the entries of both estimators over the
$100$ paths. On the $180$
entries where $A_0$ is zero, shown in red, the mean absolute value of the MLE is
$0.301$, averaged over the three values of $H$ shown; this is the
error of order $T^{-1/2}$ described above. The Lasso estimator sets on
average $132$ of these entries exactly to zero, and its mean
absolute value there is $0.048$. It also shrinks the nonzero
off-diagonal entries towards zero. Both effects reflect the optimality
condition \eqref{stat:KKT}, which can be written as
$\widehat A_\lambda=\widehat A_{\mathrm{MLE}}-\lambda\,UC_T^{-1}$ with
$U\in\partial\|\widehat A_\lambda\|_1$. \Cref{stat:support} bounds the number of
nonzero entries of the Lasso estimator by a multiple of $s_0$. Over the six
dimensions, the Lasso estimator has on average between
$0.9\,s_0$ and
$2.3\,s_0$ nonzero entries, whereas all $d^2=5s_0$ entries of the
MLE are nonzero.

\subsection{Hurst index and horizon}\label{sec:sim-hurst}

\begin{figure}[!tb]
\centering
\includegraphics[width=0.92\textwidth]{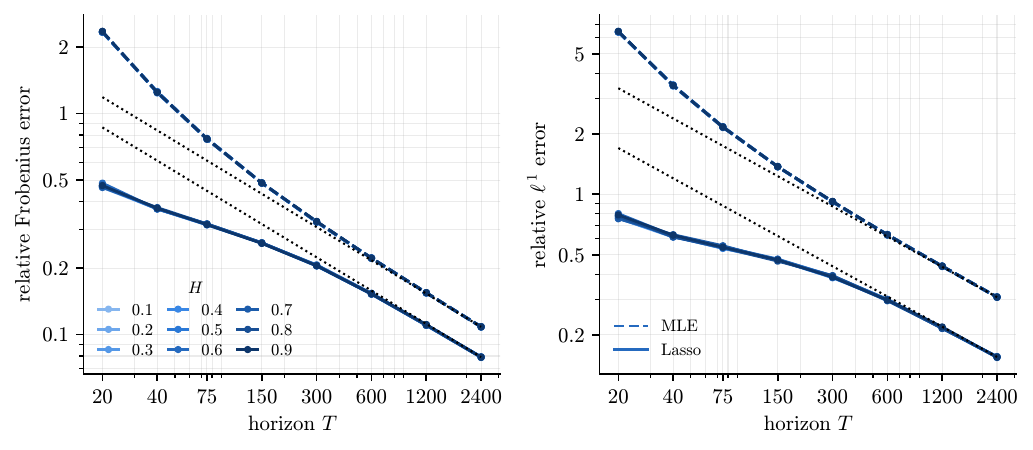}
\caption{Relative errors $\|\widehat A-A_0\|_F/\|A_0\|_F$ (left) and
$\|\widehat A-A_0\|_1/\|A_0\|_1$ (right) of the MLE (dashed) and the Lasso
estimator (solid) against $T$ on logarithmic scales, for $d=30$ and
$s_0=180$, with one curve for each $H\in\{0.1,0.2,\dots,0.9\}$.
Each curve is the mean over the independent paths. The dotted lines
have slope $-1/2$, which is the order in $T$ that the bounds \eqref{stat:Frobenius} and
\eqref{stat:l1} give for the Frobenius error and the $\ell^1$ error of the Lasso
estimator when the penalty is taken at equality in \eqref{stat:penalty}.}
\label{fig:sim-rate}
\end{figure}

We now fix the drift matrix with $d=30$ and $s_0=180$ and
let the horizon grow from $T=20$ to $T=2400$, for
each of the nine values of $H$, again reporting the errors relative to the
norm of $A_0$ (\cref{fig:sim-rate}). With the penalty at
equality in \eqref{stat:penalty}, the bounds \eqref{stat:Frobenius} and \eqref{stat:l1} give the order $T^{-1/2}$
for both the Frobenius error and the $\ell^1$ error of the Lasso estimator,
for every fixed $H\in(0,1)$. On logarithmic scales, the slopes of the mean
errors against $T$ are close to this exponent at long horizons for every
$H$: between $T=1200$ and $2400$, the slope lies between
$-0.49$ and $-0.48$ for the Frobenius error and
between $-0.50$ and $-0.46$ for the $\ell^1$ error. At
short horizons, the slopes are flatter, since the Lasso estimator does not
yet select all nonzero entries of $A_0$: at $T=20$ it selects
on average $59$ of the $180$, and at
$T=2400$ all of them in $891$ of the $900$ paths.

The error of the MLE exceeds that of the Lasso estimator at every horizon,
and the gap widens as the horizon shortens. The ratio of the mean
Frobenius errors increases from $1.4$ at $T=2400$
to $5.0$ at $T=20$, and that of the mean
$\ell^1$ errors from $2.0$ to $8.3$. For
$T\le150$, the $\ell^1$ error of the MLE is larger than
$\|A_0\|_1$ itself, whereas that of the Lasso estimator stays below
$\|A_0\|_1$ at every horizon.

Finally, we turn to the Hurst index. After the transform of \cref{sec:model},
$H$ enters the model \eqref{eq:transformed-model} only through the regressor $Q$ and the
quadratic variation $w^H$, and the bounds of \cref{sec:main-results} have the same
orders in $s_0$, $d$, and
$T$ for every $H\in(0,1)$. In agreement with this, the errors of both
estimators behave in the same way for all nine values of $H$. The curves
overlap at every horizon in \cref{fig:sim-rate}, where the mean
Frobenius errors for different values of $H$ differ by at most
$5\%$, and at every dimension in
\cref{fig:sim-main}.

\FloatBarrier

\bibliographystyle{plainnat}
\bibliography{references}

\newpage

\appendix

\section{Numerical details of the simulation study}\label{app:sim}

This appendix describes how the paths of \cref{sec:simulation} are
simulated, how the statistics $C_T$ and $\widehat S_T$ are computed from
them, and how the penalty is chosen.

\subsection{Discretisation and the likelihood transform}\label{app:sim-design}

The estimators require a continuous record, which we replace by its values
on a grid $t_i=i\,\Delta t$, $i=0,\dots,n$, with $n\,\Delta t=T$ and
$\Delta t=0.0025$. The increments of $W^H$ on the grid are generated exactly
by circulant embedding; see \citet{Davies1987},
\citet{Dietrich1997}, and
\citet{Craigmile2003}. The path of \eqref{eq:model} is advanced by the
trapezoidal rule,
$X_{t_{j+1}}-X_{t_j}=-A_0\bar X_j\,\Delta t+(W^H_{t_{j+1}}-W^H_{t_j})$ with
$\bar X_j=(X_{t_j}+X_{t_{j+1}})/2$ and $X_0=0$.

With $b=1/2-H$, the kernel \eqref{eq:fundamental-kernel} is
$k_H(t,s)=\kappa_H^{-1}s^{b}(t-s)^{b}$, so that for any input $g$
\begin{equation}\label{eq:sim-conv}
  \int_0^t k_H(t,s)\,g(s)\dd s
  =\kappa_H^{-1}\int_0^t (t-s)^{b}\,\big\{s^{b}g(s)\big\}\dd s ,
\end{equation}
a convolution of the function $u\mapsto u^{b}$ with the weighted path
$s\mapsto s^{b}g(s)$. The process $D$ in \eqref{eq:transformed-processes} has this form with $g=X$, and
the fundamental semimartingale $Z$ of \cref{sec:model} has it with
$\dd X_s$ in place of $g(s)\dd s$. On the grid, we replace
$u^{b}$ on each cell by its average
$\omega_k=(\Delta t)^{-1}\int_{k\Delta t}^{(k+1)\Delta t}u^{b}\dd u$,
which is finite even when $b<0$, and obtain
\begin{equation}\label{eq:sim-transform}
  Z_{t_i}\approx\kappa_H^{-1}\sum_{j<i}\tilde\omega_{i-1-j}\,\tilde\omega_j\,
  (X_{t_{j+1}}-X_{t_j}),
  \qquad
  D_{t_i}\approx\kappa_H^{-1}\sum_{j<i}\tilde\omega_{i-1-j}\,\tilde\omega_j\,
  \bar X_j\,\Delta t ,
\end{equation}
where $\tilde\omega_k=r_k\omega_k$. Each sum is a discrete convolution, which
the fast Fourier transform evaluates for all $i$ at once at $O(n\log n)$
cost, in contrast to the $O(n^2)$ cost of direct summation. The
factor $r_k$ differs from one only in a boundary layer next to $s=t$ and
$s=0$. There it adjusts the cell averages so that the increments of the
discretised fundamental martingale are, to a good approximation,
uncorrelated with the preceding noise increments. It is obtained, once for each $H$, from the best linear
predictor of $M_{t_i}$ given the noise increments on the grid. The
regressor is the backward difference
$Q_{t_i}\approx(D_{t_i}-D_{t_{i-1}})/(w^H_{t_i}-w^H_{t_{i-1}})$, used on
$[t_i,t_{i+1})$ so that it is predictable, and $C_T$ and $\widehat S_T$ in
\eqref{eq:information-score} are the corresponding left-point sums. On the grid, the limit of the
MLE as $T\to\infty$ differs from $A_0$ by a term of order $\Delta t$: at
$H=1/2$, the squared Frobenius norm of this term is $0.0011$ for the matrix of
\cref{sec:sim-hurst}, where the mean of
$\|\widehat A_\lambda-A_0\|_F^2$ at the longest horizon $T=2400$ is
$0.81$.

\subsection{Drift matrices}\label{app:sim-drift}

The true drift matrix is $A_0=2\,I_d+A_{\mathrm{off}}$, where
$A_{\mathrm{off}}$ is sparse and nonsymmetric with zero diagonal. Its $s_0-d$ nonzero entries are
spread evenly over the rows in random columns, with random signs and
magnitudes uniform on $[0.5,1]$, and $A_{\mathrm{off}}$ is then rescaled so
that $\|A_{\mathrm{off}}\|_{\op}=1$. The symmetric part of $A_0$ is
therefore bounded below by $I_d$, and Assumption~\ref{ass:semigroup} holds with
$\xi_0=1$, $\ell_0\ge1$, and $a_0\le3$ for every $d$. Thus the constants in
\eqref{stat:constants} can be taken independent of the dimension. Since
$\|A_{\mathrm{off}}\|_F^2\le d\,\|A_{\mathrm{off}}\|_{\op}^2$, we
also have $4d\le\|A_0\|_F^2\le5d$, while $A_0$ has $0.2\,d^2$ nonzero
entries. For $d=5$, we have $s_0=d$, so that
$A_{\mathrm{off}}=0$ and $A_0=2\,I_5$; for $d\ge10$ and the matrices
have complex eigenvalues.

\subsection{Choice of the penalty}\label{app:sim-penalty}

The bounds of \cref{stat:oracle} and \cref{stat:exact,stat:support} hold for a deterministic
penalty satisfying \eqref{stat:penalty}. Through \eqref{stat:constants} and \eqref{stat:RE-parameters}, this penalty depends on
the constants $\xi_0$, $\ell_0$, and $a_0$ of the drift matrix $A_0$, which
is unknown in practice. We therefore choose $\lambda$ from the observed path. For a path
observed on $[0,T]$, we compute the Lasso estimator $\widehat A_\lambda$ for
$60$ penalties on a geometric grid, from $\|\widehat S_T\|_{\max}$, the
smallest penalty for which the estimator is zero, down to $10^{-3}$ times
this value, by cyclic coordinate descent with warm starts along the grid, as
in \citet{Friedman2010}. Among these, we take
the penalty minimising Akaike's criterion
\begin{equation}\label{eq:sim-aic}
  -\ell_T(\widehat A_\lambda)+\|\widehat A_\lambda\|_0
  =T\,L_T(\widehat A_\lambda)+\|\widehat A_\lambda\|_0 ,
\end{equation}
where $\ell_T$ and $L_T$ are given in \eqref{eq:loglikelihood} and \eqref{eq:loss}. In Gaussian linear
regression, the number of nonzero coefficients is an unbiased estimate of
the degrees of freedom of the Lasso estimator, by \citet{Zou2007}, so that twice the criterion estimates
the prediction error without bias, up to a term not depending on $\lambda$. The
analogue of the prediction error here is $T$ times the error
$\|(\widehat A_\lambda-A_0)Q\|_{L_T^2}^2$ in \eqref{stat:prediction}, and no noise level has
to be estimated, since the quadratic variation of $M$ is known. The penalty is thus selected from the whole path on
$[0,T]$, separately for each path and each horizon. \citet[Section~5]{Ciolek2020} instead select the
penalty on a held-out final segment of the path. Since the penalty is
data-driven, \cref{sec:simulation} compares the errors with the
bounds of \cref{sec:main-results} only in their order in $d$ and $T$.

\newpage

\section{Likelihood and fundamental martingale transformation}
\label{sec:likelihood}\label{app:girsanov}

\subsection{The finite-horizon change of measure}

\begin{lemma}
\label{app:Volterra-exponential}
Let $M$ be a $d$-dimensional continuous Gaussian martingale in its
completed natural filtration, with bracket $w_tI_d$, where $w$ is
deterministic, continuous, strictly increasing, and finite on
$[0,T]$. Suppose that
\[
 q_t=\int_0^t\phi(t,r)\dd M_r,\qquad
 \int_0^T\int_0^t\|\phi(t,r)\|_F^2\dd w_r\dd w_t<\infty
\]
has a predictable version. For every fixed $B\in\R^{d\times d}$,
\begin{equation}\label{app:exponential}
 \mathcal E_t
 =\exp\left\{-\int_0^t(Bq_s)^\top\dd M_s
              -\frac12\int_0^t\|Bq_s\|_2^2\dd w_s\right\}
\end{equation}
is a true martingale on $[0,T]$.
\end{lemma}

\begin{proof}
The assumed integrability makes $\mathcal E$ a nonnegative local
martingale. Set
$f(t)=\int_0^t\|B\phi(t,r)\|_F^2\dd w_r$.
The finite measure $f(t)\dd w_t$ has no atoms, so a finite
deterministic partition $0=t_0<\cdots<t_n=T$ can be chosen with
\begin{equation}\label{app:partition}
 \int_{t_{j-1}}^{t_j}f(t)\dd w_t<\frac14
 \quad\text{for every }j.
\end{equation}
Fix one interval $[a,b]$. Conditional on the past at $a$,
\[
 Bq_t=m_t+G_t,\qquad
 m_t=\int_0^aB\phi(t,r)\dd M_r,\qquad
 G_t=\int_a^tB\phi(t,r)\dd M_r .
\]
As elements of $L^2([a,b],\dd w;\R^d)$, $m$ has finite norm
almost surely, while $G$ is centered Gaussian and independent of
the past. Its covariance eigenvalues $(\gamma_k)$ satisfy
\[
 \sum_k\gamma_k\le\int_a^bf(t)\dd w_t<\frac14.
\]
Thus
$\E\exp\{\|G\|_{L^2(\dd w)}^2\}
=\prod_k(1-2\gamma_k)^{-1/2}<\infty$.
The product is finite since the eigenvalues are summable and
bounded strictly below $1/2$.
Using $\|m+G\|^2/2\le\|m\|^2+\|G\|^2$ shows that
\[
 \E\left[\left.
 \exp\left\{\frac12\int_a^b\|Bq_t\|_2^2\dd w_t\right\}
 \right|\mathcal F_a^M\right]<\infty
 \quad\text{almost surely}.
\]
On the canonical Gaussian path space, apply Novikov's criterion
under the regular conditional law with the past fixed. The
exponential increment on $[a,b]$ has conditional expectation one.
This conclusion depends only on the law, so it holds on the
original space as well. Iterating over the partition gives
$\E\mathcal E_T=1$. The supermartingale property of a nonnegative
local martingale then gives the martingale property on the whole
interval. We use the usual continuous-martingale version of
Novikov's criterion and Girsanov's theorem; see
\citet[Chapter VIII]{RevuzYor1999}.
\end{proof}

\begin{proposition}\label{app:likelihood-ratio}
For every $A\in\R^{d\times d}$ and every finite $T>0$, the laws
$\PP_A$ and $\PP_{A_0}$ are equivalent on the observation
sigma-field, and
\begin{equation}\label{app:RN}
 \log\frac{\dd\PP_A}{\dd\PP_{A_0}}
 =-\int_0^T((A-A_0)Q_t)^\top\dd M_t
  -\frac12\int_0^T\|(A-A_0)Q_t\|_2^2\dd w_t^H
 =\ell_T(A)-\ell_T(A_0).
\end{equation}
\end{proposition}

\begin{proof}
Apply \cref{app:Volterra-exponential} to $Q$ constructed
in \cref{op:transfer} and $B=A-A_0$.
Its terminal value is a strictly positive probability density.
Under the resulting equivalent measure, Girsanov's theorem
makes
\[
 M_t^A=M_t+\int_0^t(A-A_0)Q_s\dd w_s^H
\]
a continuous martingale with bracket $w_t^HI_d$.
The Brownian characterization after the deterministic time
change shows that $M^A$ has the same Gaussian law as $M$.

To reconstruct the fractional noise, for each $t$ let
$g_t\in\mathcal G_T$ be the deterministic representer, supported
on $[0,t]$, such that $W_t^H=\int_0^Tg_t(s)\dd M_s$
componentwise. It exists by \eqref{op:equal-past-spans}, and
\eqref{op:control-map} gives
$(\mathcal W_{H,T}^{-1}q)(t)=\langle g_t,q\rangle_{\mathcal G_T}$.
Under the new measure the process
$W_t^{H,A}=\int_0^Tg_t(s)\dd M_s^A$ therefore has the covariance
of standard fractional Brownian motion and admits its continuous
version. With $B=A-A_0$, we have
\[
 W_t^{H,A}-W_t^H
 =\int_0^Tg_t(s)BQ_s\dd w_s^H
 =\bigl((\mathcal W_{H,T}^{(d)})^{-1}(BQ)\bigr)(t)
 =BF_t,
 \qquad F_t=\int_0^tX_s\dd s.
\]
For the first equality, approximate $g_t$ in $\mathcal G_T$ by
deterministic simple functions. Their stochastic integrals
converge in probability under the respective measures, and
equivalence preserves convergence in probability. The drift
integrals converge pathwise by Cauchy-Schwarz, because
$BQ\in\mathcal G_T^{(d)}$ almost surely.
The last equality uses \eqref{op:F-control} and the componentwise
action of the scalar operator. Equality at rational times and
continuity prove the displayed identity simultaneously in $t$.
Consequently
$X_t=-\int_0^t AX_s\dd s+W_t^{H,A}$.
The unique pathwise solution of this linear equation identifies
the new observation law with $\PP_A$. The positive density proves
equivalence. No stability requirement on the candidate $A$ is
needed on a finite interval.
Finally, substitute
$\dd M_t=\dd Z_t+A_0Q_t\dd w_t^H$ into the first expression in
\eqref{app:RN} and expand the square to obtain the likelihood
difference.
\end{proof}

\subsection{Nondegeneracy of the empirical information}

\begin{proposition}\label{app:positive-definite}
For each $T>0$, $C_T$ is positive definite almost surely.
Consequently the estimators in \cref{sec:model} are well defined.
\end{proposition}

\begin{proof}
The Cameron-Martin space of a scalar fractional Brownian motion
is $I_{0+}^{H+1/2}L^2(0,T)$ as a set by \cref{frac:factor}.
For each integer $m\ge1$, the function
\[
 f_m(t)=\frac{\Gamma(m+1)}{\Gamma(m+1-H-1/2)}
              t^{m-H-1/2}
\]
belongs to $L^2(0,T)$ since $m-H-1/2>-1/2$, and the
Beta-integral identity gives $I_{0+}^{H+1/2}f_m(t)=t^m$.
Hence this Cameron-Martin space contains all polynomials
vanishing at zero and is dense in $C_0[0,T]$.
The support of a Gaussian law is the closure of its
Cameron-Martin space \citep{DecreusefondUstunel1999,Picard2011},
so $W^H$ has full support in $C_0([0,T];\R^d)$.
The solution map \eqref{eq:pathwise-solution} is a continuous
linear bijection of that space with inverse
$x\mapsto x+A_0\int_0^\cdot x_s\dd s$. Thus $X$ also has full
support.

Choose $0<t_1<\cdots<t_d\le T$. Every nonzero linear combination
of the coordinates of $(X_{t_1},\ldots,X_{t_d})$ is a nonzero
continuous linear functional on $C_0([0,T];\R^d)$, as can be
seen by prescribing its values at these finitely many times.
Full support implies that this functional has positive
variance. The Gaussian vector of evaluations is therefore
nondegenerate and has a Lebesgue density on $\R^{d^2}$.
The determinant of the matrix with columns $X_{t_1},\ldots,X_{t_d}$
is a nonzero polynomial in its entries, whose zero set has
Lebesgue measure zero. These columns span $\R^d$ almost surely.

On the probability-one event where this spanning property and
\eqref{op:D-Q} hold, take any $v$ with $v^\top C_Tv=0$.
Then $v^\top Q=0$ almost everywhere for $\dd w^H$, and
$v^\top D_t=0$ for all $t$. With $b=1/2-H$, the definition of $D$
gives
\[
 0=v^\top D
   =\frac{\Gamma(b+1)}{\kappa_H}
        I_{0+}^{b+1}\bigl(t^b v^\top X_t\bigr).
\]
Here $b\in(-1/2,1/2)$ and $t^b v^\top X_t\in L^1(0,T)$.
Fractional integration is injective on $L^1$: compose with
$I_{0+}^{n-b-1}$ for an integer $n>b+1$, and differentiate the
resulting $n$-fold integral $n$ times.
It follows that $v^\top X=0$ almost everywhere, hence everywhere
by continuity. Consequently $v=0$.
This argument is pathwise and applies also to a random null
direction, proving positive definiteness.
\end{proof}

\end{document}